\def\AAClean{1}

\newif\ifAAclass
\ifdefined\AAJournal\AAclasstrue\else\AAclassfalse\fi
\ifAAclass
\documentclass{ws-aa}
\else
\documentclass[11pt,a4paper]{article}
\usepackage[margin=28mm]{geometry}
\usepackage{amsmath,amssymb,amsthm}
\newtheorem{theorem}{Theorem}[section]
\newtheorem{proposition}{Proposition}[section]
\newtheorem{lemma}{Lemma}[section]
\newtheorem{corollary}{Corollary}[section]
\numberwithin{equation}{section}
\newcommand{\keywords}[1]{\par\smallskip\noindent\textit{Keywords.} #1\par}
\newcommand{\ccode}[1]{\par\smallskip\noindent #1\par}
\fi
\usepackage{mathtools,graphicx,mathrsfs}
\newcommand{\SetFigureLayout}[5]{%
  \expandafter\def\csname figScaleX:#1\endcsname{#2}%
  \expandafter\def\csname figScaleY:#1\endcsname{#3}%
  \expandafter\def\csname figShiftX:#1\endcsname{#4}%
  \expandafter\def\csname figShiftY:#1\endcsname{#5}%
}
\newsavebox{\aaFigureBox}
\newcommand{\ScaleFigure}[2]{%
  \begingroup
    \sbox{\aaFigureBox}{\scalebox{\csname figScaleX:#1\endcsname}[\csname figScaleY:#1\endcsname]{#2}}%
    \makebox[\wd\aaFigureBox][l]{%
      \hspace*{\csname figShiftX:#1\endcsname}%
      \raisebox{\csname figShiftY:#1\endcsname}[\ht\aaFigureBox][\dp\aaFigureBox]{\usebox{\aaFigureBox}}}%
  \endgroup
}
\SetFigureLayout{v7-beam-orbits}{1}{1}{0pt}{0pt}
\SetFigureLayout{intro-rates}{1}{1}{0pt}{0pt}
\SetFigureLayout{intro-rates-width}{1}{1}{0pt}{0pt}
\SetFigureLayout{intro-rates-magnitude}{1}{1}{0pt}{0pt}
\SetFigureLayout{orbit-quotient}{1}{1}{0pt}{0pt}
\SetFigureLayout{activation-examples}{1}{1}{0pt}{0pt}
\SetFigureLayout{width-parameter-curve}{1}{1}{0pt}{0pt}
\SetFigureLayout{v7-diffusion-profile}{1}{1}{0pt}{0pt}
\SetFigureLayout{proof-cells}{1}{1}{0pt}{0pt}
\SetFigureLayout{proof-cells-chart}{1}{1}{0pt}{0pt}
\SetFigureLayout{proof-cells-angle}{1}{1}{0pt}{0pt}
\SetFigureLayout{v7-proof-geometry}{1}{1}{0pt}{0pt}
\SetFigureLayout{v7-increment-scales}{1}{1}{0pt}{0pt}
\SetFigureLayout{dta-cancellation}{1}{1}{0pt}{0pt}
\SetFigureLayout{v7-simulation-branches}{1}{1}{0pt}{0pt}
\SetFigureLayout{shifted-majority}{1}{1}{0pt}{0pt}
\SetFigureLayout{cap-projection}{1}{1}{0pt}{0pt}
\SetFigureLayout{quotient-metric}{1}{1}{0pt}{0pt}
\SetFigureLayout{polar-speed}{1}{1}{0pt}{0pt}
\SetFigureLayout{polar-taylor}{1}{1}{0pt}{0pt}
\SetFigureLayout{cap-packing}{1}{1}{0pt}{0pt}
\SetFigureLayout{v7-orbit-packing}{1}{1}{0pt}{0pt}
\SetFigureLayout{near-axial-transition}{1}{1}{0pt}{0pt}
\SetFigureLayout{axial-residual}{1}{1}{0pt}{0pt}
\SetFigureLayout{angular-grid}{1}{1}{0pt}{0pt}
\SetFigureLayout{resource-regimes}{1}{1}{0pt}{0pt}
\SetFigureLayout{sample-run-lookup}{1}{1}{0pt}{0pt}

\let\bm\relax
\usepackage{bm,booktabs,array,tabularx,float}
\usepackage{xcolor,tikz}
\usetikzlibrary{arrows.meta,positioning,calc,decorations.pathreplacing,backgrounds,patterns,fit,shapes.geometric}
\IfFileExists{needspace.sty}{\usepackage{needspace}}{\providecommand{\Needspace}[1]{}}
\usepackage[hidelinks,hypertexnames=false]{hyperref}
\usepackage{lineno}
\definecolor{revisionblue}{RGB}{0,0,255}
\ifdefined\AAClean
  \newcommand{\revise}[1]{#1}
\else
  \newcommand{\revise}[1]{{\color{revisionblue}#1}}
\fi

\providecommand{\urlstyle}[1]{}
\let\epsilon\varepsilon
\ifAAclass\providecommand{\wsdraftnote}{}\renewcommand{\wsdraftnote}{}\fi
\makeatletter
\long\def\@makecaption#1#2{%
  \vskip\abovecaptionskip
  \begingroup\centering
    \ifAAclass\figurecaptionfont #1.\enspace #2\par
    \else\normalfont #1:\enspace #2\par\fi
  \endgroup
  \vskip\belowcaptionskip}
\makeatother
\begin{document}
\ifAAclass
\markboth{H. Chen, Q. Ye \& S. Zhang}{Sharp Neural Network Approximation on Spheres}
\catchline{}{}{}{}{}
\title{Sharp Neural Network Approximation on Spheres: Axial Symmetry, Width, and Parameter Bounds}
\author{Hengjie Chen}
\address{School of Mathematical Sciences, South China Normal University,\\
Guangzhou, China\\
\email{hengjiec@m.scnu.edu.cn}}
\author{Qi Ye\thanks{Corresponding author.}}
\address{School of Mathematical Sciences, South China Normal University,\\
Key Laboratory of Mathematical Foundation and Computation in Nonlinear Sciences of Guangdong Higher Education Institutes, South China Normal University,\\
Guangdong Key Laboratory of Applied Mathematics and Artificial Intelligence,\\
Guangzhou, China\\
\email{yeqi@m.scnu.edu.cn}}
\author{Shijun Zhang}
\address{Department of Applied Mathematics, The Hong Kong Polytechnic University,\\
Hong Kong SAR, China\\
\email{shijun.zhang@polyu.edu.hk}}
\maketitle
\else
\begin{center}
{\Large\bfseries 
Sharp Neural Network Approximation on Spheres: Axial Symmetry, Width, and Parameter Bounds
\par}
\vspace{1.6em}
\newcommand{\authorentry}[3]{%
  \begin{minipage}{0.95\linewidth}\centering
    {\normalsize\bfseries #1\par}\vspace{3pt}
    {\small #2\par}
    {\small\href{mailto:#3}{\texttt{#3}}\par\vspace{0.7em}}
  \end{minipage}\par\vspace{.72em}}
\authorentry{Hengjie Chen}
  {School of Mathematical Sciences, South China Normal University
  % \\ Guangzhou, China
  }
  {hengjiec@m.scnu.edu.cn}
\authorentry{Qi Ye}
  {School of Mathematical Sciences, South China Normal University\\
   Key Laboratory of Mathematical Foundation and Computation in Nonlinear Sciences\\
   of Guangdong Higher Education Institutes, South China Normal University\\
   % \\
   % Guangzhou, China
   }
  {yeqi@m.scnu.edu.cn}
\authorentry{Shijun Zhang}
  {Department of Applied Mathematics, 
  % The 
  Hong Kong Polytechnic University
  % \\Hong Kong SAR, China
  }
  {shijun.zhang@polyu.edu.hk}
\end{center}
\fi

\ifAAclass
\linenumbers[1]
\fi

\begin{abstract}
We study the approximation of functions on the $d$-dimensional unit sphere $\mathbb S^d$ by neural networks of fixed depth and hidden width at most $N$, with all parameters bounded in magnitude by $T\ge 1$. For $0<\beta\le1$, the unit geodesic $\beta$-H\"older class consists of functions bounded in absolute value by one whose values differ by at most $r^\beta$ over geodesic distance $r$. For a family of perturbed dyadic--triangular activations, we prove that, at a suitable fixed depth and for any width $N$, the optimal worst-case uniform error on this class is of order $B^{-\beta/d}$, where $B=N^2\ln(eNT)$. For each target and each such pair $(N,T)$, a single choice of parameters yields the same approximant throughout the activation family. This approximant also achieves the optimal error order for geodesic increments at every scale. For functions constant on each latitude about a prescribed axis, the sharp order improves to $B^{-\beta}$. The axial width and depth thresholds are absolute, and both comparison constants are independent of $d$ at fixed depth. If the oscillation on every latitude is at most $2\eta$, $0\le\eta\le1$, the sharp order for unrestricted outputs is $\max\{B^{-\beta},\min\{\eta,B^{-\beta/d}\}\}$ whenever both constructions are available.
\end{abstract}


\section{Introduction}\label{sec:intro}\label{sec:intro-contributions}
\begin{figure}[htbp]\centering
\ScaleFigure{v7-beam-orbits}{\includegraphics[width=.75\linewidth]{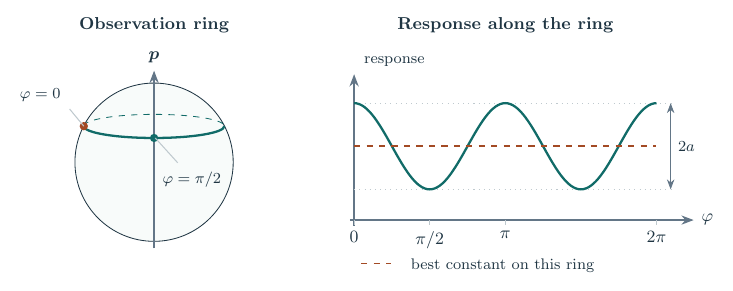}}
\caption{On one latitude, let the response at azimuth $\varphi$ be $m+a\cos(2\varphi)$, with midpoint $m$ and amplitude $a\ge0$. The best constant prediction is $m$, with maximum error $a$.}\label{fig:v7-beam-orbits}
\end{figure}

Many physical measurements record a response as a function of direction. Their natural domain is the unit sphere $\mathbb S^d$ in $\mathbb R^{d+1}$. Symmetry can reduce the number of variables needed to describe such a response. Fix a unit vector specifying an axis. Directions at the same angle to it form a latitude. A function constant on each latitude is \emph{axially symmetric} (or simply \emph{axial}) and is determined by its profile along one meridian.
A telescope beam, for example, assigns a sensitivity to each direction on the sky. The Wilkinson Microwave Anisotropy Probe team used observations of Jupiter to measure its beam and assess the effect of residual asymmetry~\cite{PageEtAl2003WMAP}. Figure~\ref{fig:v7-beam-orbits} illustrates the variation that an axial model must leave unresolved. A similar distinction arises in diffusion magnetic resonance imaging. A single coherently oriented fibre population has a modelled response depending only on the angle to the fibre axis (Fig.~\ref{fig:v7-diffusion-profile})~\cite{TournierEtAl2004Deconvolution,PatelEtAl2010Mesh}. Several fibre orientations in one voxel can produce variation within a latitude.

\subsubsection*{The gain from axial symmetry}
How much does symmetry improve the approximation rate? We consider functions bounded in absolute value by one whose values differ by at most $r^\beta$ when the shortest arc between the two points has length $r$, where $0<\beta\le1$. These functions form the unit geodesic $\beta$-H\"older class. The networks take Cartesian inputs, have hidden width at most $N$, and have all parameters bounded in magnitude by $T\ge1$. For the activation family described below, at a suitable fixed depth and for admissible widths, \revise{the optimal worst-case uniform error has order}
\begin{equation*}
 \begin{cases}
  [N^2\ln(eNT)]^{-\beta/d}, & \text{for general functions on }\mathbb S^d,\\[3pt]
  [N^2\ln(eNT)]^{-\beta},   & \text{under axial symmetry about a prescribed axis.}
 \end{cases}
\end{equation*}
Here $\ln$ denotes the natural logarithm. \revise{For $d>1$, axial symmetry improves the exponent from $\beta/d$ to $\beta$. The axial width and depth thresholds are absolute. At fixed depth the constants in both axial bounds are independent of $d$, even though the lower bound allows arbitrary network outputs.} The axial construction recovers the polar angle accurately from Cartesian height even near the poles (Theorem~\ref{thm:axial}).

For approximate symmetry, half the largest oscillation on a latitude is the smallest uniform error attainable by any axial function (Proposition~\ref{prop:approx-axis}). \revise{How much can one gain by allowing non-axial outputs? Write $B=N^2\ln(eNT)$ and let $\eta$ bound this defect. For $d>1$, the worst-case error stays of order $B^{-\beta}$ up to $\eta=B^{-\beta}$, grows proportionally to $\eta$ up to $\eta=B^{-\beta/d}$, and then stays of order $B^{-\beta/d}$ (Corollary~\ref{cor:axial-defect}).}

\subsubsection*{Sharp rates across an activation family}
\begin{figure}[htbp]\centering
\ScaleFigure{activation-examples}{\includegraphics[width=.7296\linewidth]{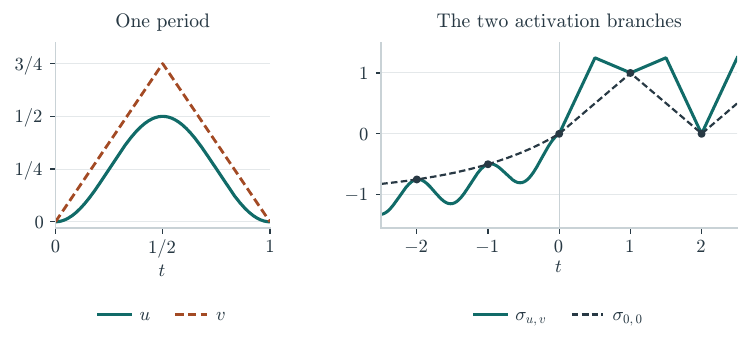}}
\caption{Examples from the activation family~\eqref{eq:dta-family} \revise{with $K_0\ge\pi/2$}. The left panel shows the smooth perturbation $u(t)=\tfrac12\sin^2(\pi t)$ and the piecewise linear perturbation $v(t)=\tfrac32\operatorname{dist}(t,\mathbb Z)$, where the distance is to the nearest integer. In the right panel, the resulting activation $\sigma_{u,v}$ and the unperturbed $\sigma_{0,0}$ agree at every integer.}\label{fig:activation-examples}
\end{figure}

\begin{figure}[htbp]\centering
\ScaleFigure{width-parameter-curve}{\includegraphics[width=.64\linewidth]{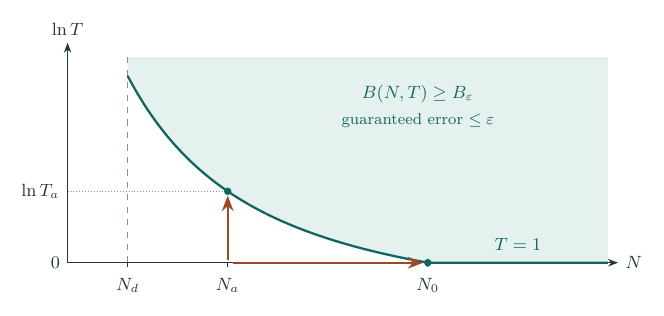}}
\caption{Width and parameter magnitude for a prescribed error $\varepsilon$. The shaded region satisfies the sufficient width threshold $N\ge N_d\asymp d$ and budget condition $B(N,T)=N^2\ln(eNT)\ge B_\varepsilon$. \revise{The figure shows the case $N_0>N_d$, where $N_0$ is the continuous width at which $B(N_0,1)=B_\varepsilon$.} A smaller admissible width $N_a$ reaches the same budget at the larger parameter bound $T_a$.}\label{fig:budget-curve}
\end{figure}

The dyadic--triangular activation of~\cite{LiShenYangZhang2026radius} combines an exponential branch with a triangular wave. We allow an independent periodic perturbation on each branch (Fig.~\ref{fig:activation-examples}). \revise{For each target and admissible pair $(N,T)$, a single choice of parameters gives exactly the same approximant for every activation in the family. Matching lower bounds for each fixed activation show that the joint dependence on $N$ and $T$ is sharp} (Theorem~\ref{thm:uniform-lower}). At fixed admissible width, increasing $T$ alone suffices to reach any prescribed accuracy. At $T=1$, the same rates quantify the gain from increasing width (Fig.~\ref{fig:budget-curve}).

The rest of the paper is organized as follows.
Section~\ref{sec:results-related} states the main results and compares them with earlier work. Section~\ref{sec:reduction} derives them from five propositions. Sections~\ref{sec:euclidean} and~\ref{sec:spherical} construct the cube approximant and its spherical counterparts. Section~\ref{sec:optimal} proves the lower bounds and treats weaker H\"older norms. Section~\ref{sec:latitude-example} studies approximate symmetry, residual models and angular sampling. Section~\ref{sec:conclusions} summarizes the findings.

\section{Main results and related work}\label{sec:results-related}
Section~\ref{sec:model} defines the function and network classes. Section~\ref{sec:main-results} gives the sharp error estimates, and Section~\ref{sec:related} compares them with earlier work.

\subsection{Notation}\label{sec:model}
\subsubsection*{Geometry and regularity}
For an integer $d\ge1$, let $\mathbb S^d=\{\bm x\in\mathbb R^{d+1}:\|\bm x\|_2=1\}$, with Euclidean norm $\|\cdot\|_2$. Vectors are columns. The shortest arc between $\bm x$ and $\bm y$ has length $d_S(\bm x,\bm y)=\arccos(\bm x^\top\bm y)$. For a scalar field $f:\mathbb S^d\to\mathbb R$ and $0<\beta\le1$, define the uniform norm and geodesic H\"older seminorm by
\begin{equation*}
 \|f\|_\infty=\sup_{\bm x\in\mathbb S^d}|f(\bm x)|,\qquad
 [f]_{\beta,S}=\sup_{\substack{\bm x,\bm y\in\mathbb S^d\\\bm x\ne\bm y}}
 \frac{|f(\bm x)-f(\bm y)|}{d_S(\bm x,\bm y)^\beta}.
\end{equation*}
Finiteness of $[f]_{\beta,S}$ defines geodesic $\beta$-H\"older continuity, with $\beta=1$ giving Lipschitz continuity. We use the unit class
$\mathcal H^\beta=\{f:\mathbb S^d\to\mathbb R:\|f\|_\infty\le1,\ [f]_{\beta,S}\le1\}$.
For any scalar field $w$, its modulus of continuity at geodesic scale $0<r\le\pi$ is
\begin{equation*}
 \omega_S(w;r)=\sup_{\substack{\bm x,\bm y\in\mathbb S^d\\d_S(\bm x,\bm y)\le r}}|w(\bm x)-w(\bm y)|.
\end{equation*}
If $\Phi$ is a scalar approximation to $f$, then $\omega_S(f-\Phi;r)$ measures the largest error in an increment between two points at distance at most $r$.

\subsubsection*{Latitudes and the prescribed axis}
\begin{figure}[htbp]\centering
\ScaleFigure{orbit-quotient}{\includegraphics[width=.67287\linewidth]{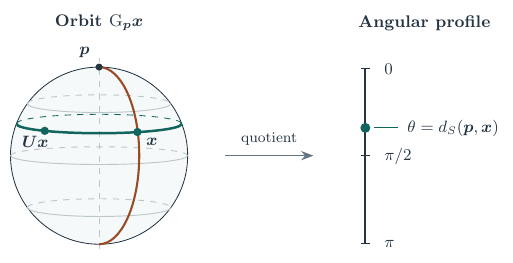}}
\caption{The stabilizer of a pole $\bm p$ moves a point along its latitude. The orbit is described by one angle, although the network receives all $d+1$ Cartesian coordinates.}\label{fig:orbit}
\end{figure}

Fix a pole $\bm p\in\mathbb S^d$ and write $\theta_{\bm p}(\bm x)=d_S(\bm p,\bm x)$ for the polar angle. Points of equal height $\bm p^\top\bm x=\cos\theta_{\bm p}(\bm x)$ form one latitude. Let $\mathrm O_{d+1}$ denote the orthogonal group and $\mathrm G_{\bm p}=\{\bm U\in\mathrm O_{d+1}:\bm U\bm p=\bm p\}$ the subgroup fixing $\bm p$. Its orbits are the latitudes, including the two singleton poles. For $d\ge2$ rotations fixing $\bm p$ have the same orbits. On the circle the subgroup includes reflection about the axis. A field constant on each latitude is \emph{axially symmetric about $\bm p$}, also called \emph{axial} or \emph{zonal}. The corresponding unit class is
\begin{equation*}
 \mathcal Z_{\bm p}^\beta
 =\{f\in\mathcal H^\beta: f(\bm U\bm x)=f(\bm x)
      \text{ for every }\bm x\in\mathbb S^d,\ \bm U\in \mathrm{G}_{\bm p}\}.
\end{equation*}
Each such field has a profile $g:[0,\pi]\to\mathbb R$ with $f(\bm x)=g(\theta_{\bm p}(\bm x))$ (Fig.~\ref{fig:orbit}). The distance between two latitudes equals the difference of their polar angles in absolute value (Lemma~\ref{lem:zonal-quotient}).

\subsubsection*{Network, graph and parameter bounds}
For a network with hidden layer widths $n_1,\ldots,n_L$ and coordinatewise activation $\sigma:\mathbb R\to\mathbb R$, the hidden vectors $\bm h_j$ and scalar output $\Phi$ satisfy
\begin{equation*}
 \bm h_0=\bm x,\qquad
 \bm h_j=\sigma(\bm A_j\bm h_{j-1}+\bm b_j)\quad(1\le j\le L),
 \qquad \Phi(\bm x)=\bm a^\top\bm h_L+b .
\end{equation*}
Here $n_0=d+1$, $\bm A_j\in\mathbb R^{n_j\times n_{j-1}}$, $\bm b_j\in\mathbb R^{n_j}$ and $(\bm a,b)\in\mathbb R^{n_L}\times\mathbb R$. A graph specifies the layer sizes and allowed connections. Its hidden width is $\max_{1\le j\le L} n_j$. \revise{An affine network with no hidden layers is assigned hidden width zero.} The parameter vector $\bm\vartheta$ collects all affine coefficients, including translations and the output coefficients. \revise{For positive integers $N,L$ and a real parameter bound $T\ge1$}, $\mathcal N_\sigma(N,L,T)$ denotes the scalar outputs on $\mathbb S^d$ of Cartesian-input networks of hidden width at most $N$, depth at most $L$ and parameter bound $\|\bm\vartheta\|_\infty\le T$. Graphs may vary. Parameters are real and calculations use exact arithmetic. We write $\ln$ for the natural logarithm, with base $e$.

\subsubsection*{Activation family}
Let $\tau(t)=\operatorname{dist}(t,2\mathbb Z)=\min_{j\in\mathbb Z}|t-2j|$, the $2$-periodic triangular wave that equals $t$ on $[0,1]$ and $2-t$ on $[1,2]$. Fix $K_0>0$. Let $\mathscr{P}_{K_0}$ \revise{be the set of all} $1$-periodic functions $u:\mathbb R\to[0,1]$ vanishing at zero and satisfying $|u(t)-u(t')|\le K_0|t-t'|$ for all real $t,t'$. For any $u,v\in\mathscr{P}_{K_0}$, define
\begin{equation}
 \sigma_{u,v}(t)=
 \begin{cases}
   2^t-1-u(t),&t<0,\\
   \tau(t)+v(t),&t\ge0,
 \end{cases}
 \qquad
 \mathscr{A}_{K_0}=\{\sigma_{u,v}:u,v\in\mathscr{P}_{K_0}\}.
 \label{eq:dta-family}
\end{equation}
The unperturbed dyadic--triangular activation (DTA) is $\sigma_{0,0}$. Every family member is bounded in absolute value by $2$ and has Lipschitz constant at most $1+K_0$. A unit shift on either branch cancels its periodic perturbation when the two evaluations are subtracted (Fig.~\ref{fig:activation-examples} and Section~\ref{sec:dta-common}). An activation is \emph{superexpressive} if one fixed finite graph can approximate every continuous target on the given domain arbitrarily well as its parameters vary.

\revise{For fixed $a,c\ne0$ and $s,t_0\in\mathbb R$, replacing $\sigma(t)$ by $a\sigma(ct+s)+t_0$ preserves the represented functions, width and depth. The adjacent affine maps absorb the change by a reparametrization common to the family. This may change the parameter bound. Our estimates use the normalization in~\eqref{eq:dta-family}.}

For nonnegative quantities $a,b$, the notation $a\lesssim b$ means $a\le Cb$ with a constant $C$ independent of $N$ and $T$. We write $a\asymp b$ when both comparisons hold, and $a=\mathcal{O}(b)$ when $|a|\le Cb$. Subscripts indicate the permitted dependences of the constants.

\subsection{Main results}\label{sec:main-results}

We first give the upper bounds for general and axially symmetric targets, then state the matching lower bound at fixed depth.

\Needspace{5\baselineskip}
\begin{theorem}[General spherical functions]\phantomsection\label{thm:general}
Fix an integer $d\ge1$ and the activation family $\mathscr A_{K_0}$ of~\eqref{eq:dta-family}, with $K_0>0$. There are positive integers $N_d,L_d$ and a constant $V_d>0$, depending only on $d$, with $d+1\le N_d\le C(d+1)$ for an absolute constant $C$. For every integer $N\ge N_d$, there is a graph depending only on $d,N$, with $d+1$ Cartesian inputs, hidden width at most $N$ and at most $L_d$ hidden layers. For every $0<\beta\le1$, $f\in\mathcal H^\beta$ and $T\ge1$, one can choose all parameters of this graph in $[-T,T]$ so that every activation $\sigma\in\mathscr A_{K_0}$ gives the same scalar output $\Phi:\mathbb S^d\to\mathbb R$, with
\begin{equation*}
 \|f-\Phi\|_\infty
 \le C_{d,\beta}\bigl[N^2\ln(eNT)\bigr]^{-\beta/d},
 \qquad [\Phi]_{\beta,S}\le V_d .
\end{equation*}
Here $C_{d,\beta}>0$ depends only on $d$ and $\beta$.
\end{theorem}
The \hyperref[sec:prove-general]{proof in Section~\ref*{sec:derivations}} combines local approximants on $d$-dimensional caps. Section~\ref{sec:linear-width} obtains the linear width threshold by evaluating them successively. For an axially symmetric target, one angular coordinate suffices globally.

\begin{theorem}[Axially symmetric spherical functions]\phantomsection\label{thm:axial}
Fix the activation family $\mathscr A_{K_0}$ of~\eqref{eq:dta-family}, with $K_0>0$. There are absolute positive integers $N_{\rm ax},L_{\rm ax}$ with the following property. For every integer $d\ge1$ and every integer $N\ge N_{\rm ax}$, there is a graph depending only on $d,N$, with $d+1$ Cartesian inputs, hidden width at most $N$ and at most $L_{\rm ax}$ hidden layers. For every pole $\bm p\in\mathbb S^d$, exponent $0<\beta\le1$, target $f\in\mathcal Z_{\bm p}^\beta$ and bound $T\ge1$, one can choose all parameters of this graph in $[-T,T]$ so that every activation $\sigma\in\mathscr A_{K_0}$ gives the same scalar output $\Phi_{\bm p}:\mathbb S^d\to\mathbb R$. This output is constant on each latitude about $\bm p$ and satisfies
\begin{equation*}
 \|f-\Phi_{\bm p}\|_\infty
 \le C_\beta\bigl[N^2\ln(eNT)\bigr]^{-\beta},
 \qquad [\Phi_{\bm p}]_{\beta,S}\le C_\beta .
\end{equation*}
The constant $C_\beta>0$ depends only on $\beta$.
\end{theorem}
The \hyperref[sec:prove-axial]{proof in Section~\ref*{sec:derivations}} recovers the polar angle from height $\bm p^\top\bm x$. Only this initial projection uses all $d+1$ coordinates, so both hidden depth and the sufficient width are independent of $d$. In the common width range, enlarging the fixed depth gives one graph for both constructions. The lower bound allows each target to choose its own graph.

\begin{theorem}[Matching lower bounds for uniform approximation]\phantomsection\label{thm:uniform-lower}
Fix an integer $d\ge1$, $0<\beta\le1$, $K_0>0$, an activation $\sigma\in\mathscr A_{K_0}$ and an integer hidden depth bound $L\ge1$. Take $(\mathcal F,k)=(\mathcal H^\beta,d)$ for general fields or $(\mathcal F,k)=(\mathcal Z_{\bm p}^\beta,1)$ for a prescribed pole $\bm p\in\mathbb S^d$. For every integer width bound $N\ge1$ and parameter bound $T\ge1$,
\begin{equation*}
 \sup_{f\in\mathcal F}\;\inf_{\Psi\in\mathcal N_\sigma(N,L,T)}
       \|f-\Psi\|_\infty
 \ge c\bigl[N^2\ln(eNT)\bigr]^{-\beta/k} .
\end{equation*}
Here $c>0$ depends only on $d,\beta,L,K_0$. The infimum ranges over scalar outputs $\Psi$ of $\sigma$-networks with $d+1$ Cartesian inputs, hidden width at most $N$, at most $L$ hidden layers and all parameters in $[-T,T]$. For axial targets the competing outputs may be arbitrary members of this network class, \revise{and $c$ can be chosen to depend only on $\beta,L,K_0$, independently of $d$ and the pole.}
\end{theorem}

The \hyperref[sec:prove-lower]{proof in Section~\ref*{sec:derivations}} \revise{applies the network covering and target packing estimates proved in Section~\ref{sec:packing}.} For a fixed depth admitting the corresponding upper construction, the bounds match for every admissible $(N,T)$, including $T=1$.

\subsubsection*{Choosing width and parameter magnitude}
To compare choices of width and parameter magnitude, abbreviate their joint contribution, as in the cube estimate of~\cite{LiShenYangZhang2026radius}, by
\begin{equation}
 B=B(N,T):=N^2\ln(eNT)=N^2(1+\ln N+\ln T).
 \label{eq:budget}
\end{equation}
Take $k=d$ for general fields and $k=1$ for axial fields. For a prescribed error $\varepsilon>0$, put $B_\varepsilon=(C/\varepsilon)^{k/\beta}$, where $C$ is the relevant upper-bound constant. At admissible widths, $B\ge B_\varepsilon$ suffices by Theorems~\ref{thm:general} and~\ref{thm:axial}. Theorem~\ref{thm:uniform-lower} gives the matching necessary order $B\gtrsim\varepsilon^{-k/\beta}$.

At $T=1$, the continuous crossing width $N_0$ in Fig.~\ref{fig:budget-curve} solves
\begin{equation*}
 N_0^2\ln(eN_0)=B_\varepsilon .
\end{equation*}
As $\varepsilon\downarrow0$, $N_0\asymp\sqrt{B_\varepsilon/\ln B_\varepsilon}$, and \revise{every admissible $N\ge\lceil N_0\rceil$ suffices at $T=1$}. At any fixed admissible integer width the same budget requires
\begin{equation*}
 \ln T\ \ge\ \max\{0,\, B_\varepsilon/N^2-1-\ln N\}.
\end{equation*}
Thus the least $T$ satisfying the sufficient condition has $\ln T\asymp\varepsilon^{-k/\beta}$ at fixed width. For general fields, a first layer of width at most $d$ misses an input direction and some smooth targets have positive error for all $T$ (Section~\ref{sec:first-width}). The axial threshold $N_{\rm ax}$ is absolute.

A spherical polynomial of degree $m$ has frequencies at most $m$ on each great circle regardless of its coefficients. Its degree must grow to resolve ever finer oscillations, whereas an admissible network graph can do so by increasing $T$ alone.

The factor $N^2$ in~\eqref{eq:budget} counts the possible connections between two hidden layers of width $N$. For $q\ge1$ with $qN$ integral, $B(qN,T)/B(N,qT)=q^2$.

\revise{The term $\ln T$ also has a bit-count interpretation at fixed absolute resolution. For example, on the grid $\Delta\mathbb Z\cap[-T,T]$ with fixed spacing $0<\Delta\le1$, a coefficient has $2\lfloor T/\Delta\rfloor+1$ possible values. Indexing these values takes $\lceil\log_2(2\lfloor T/\Delta\rfloor+1)\rceil$ bits. Thus doubling $T$ adds approximately one bit per coefficient for large $T/\Delta$, and $\ln T=(\ln 2)\log_2 T$ measures the contribution of the allowed range to this count. Our theorems allow real coefficients in exact arithmetic; the precision needed to preserve the stated approximation rates under quantization is a separate question.}

\subsubsection*{From full fields to profiles}
Covering $\mathbb S^d$ at angular resolution $h$ takes order $h^{-d}$ patches, while a polar profile requires only order $h^{-1}$ intervals. \revise{A budget of order $B$ quantized samples therefore gives angular resolutions of order $B^{-1/d}$ and $B^{-1}$, respectively.} \revise{Direct approximation in height can lose half the H\"older exponent. For instance, $g(\theta)=(\theta/\pi)^\beta$ is a unit angular profile, but $g(\arccos(1-s))-g(0)\sim\pi^{-\beta}(2s)^{\beta/2}$ as $s\downarrow0$.} To retain exponent $\beta$, Proposition~\ref{prop:polar} recovers the normalized angle to accuracy $\mathcal{O}(B^{-1})$ with bounded angular Lipschitz constant.

\subsubsection*{Uniform errors and errors in increments}
On the circle, the functions $f_m(\theta)=m^{-\beta/2}\sin(m\theta)$ converge uniformly to zero. Yet their values at $0$ and $\pi/(2m)$ give $[f_m]_{\beta,S}\ge(2/\pi)^\beta m^{\beta/2}$. Controlling the seminorm therefore bounds the variation on short arcs.

\begin{figure}[H]\centering
\ScaleFigure{v7-increment-scales}{\includegraphics[width=.804\linewidth]{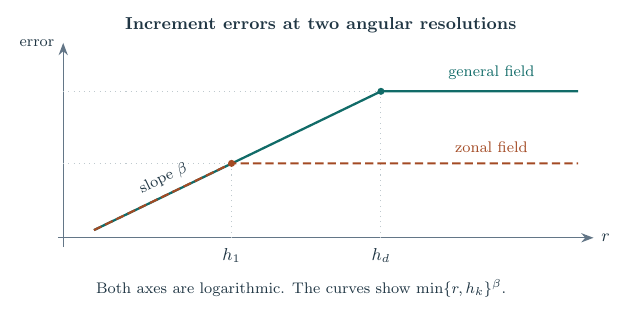}}
\caption{The rates from Corollary~\ref{cor:sharp-increments} on logarithmic axes. \revise{For $d>1$, the} small-distance bound $r^\beta$ meets the uniform-error scale at $h_d=[N^2\ln(eNT)]^{-1/d}$ for general fields and at $h_1=[N^2\ln(eNT)]^{-1}$ for axial fields.}\label{fig:v7-increment-scales}
\end{figure}

\begin{corollary}[Errors in increments at every angular scale]\phantomsection\label{cor:sharp-increments}
Fix an integer $d\ge1$, $0<\beta\le1$ and $K_0>0$. Take $(\mathcal F,k)=(\mathcal H^\beta,d)$ or $(\mathcal F,k)=(\mathcal Z_{\bm p}^\beta,1)$ for a prescribed pole $\bm p\in\mathbb S^d$. For an integer width bound $N\ge1$ and parameter bound $T\ge1$, set $h=[N^2\ln(eNT)]^{-1/k}$.

Suppose $N\ge N_d$ in the general case or $N\ge N_{\rm ax}$ in the axial case. For each $f\in\mathcal F$, let $\Phi$ be the common scalar output in Theorem~\ref{thm:general} or~\ref{thm:axial}, respectively. The graph has hidden width at most $N$, depth at most $L_d$ or $L_{\rm ax}$, respectively, and all parameters lie in $[-T,T]$. Then for every $0<r\le\pi$,
\begin{equation*}
 \omega_S(f-\Phi;r)\le C_{d,\beta}\min\{r,h\}^{\beta}.
\end{equation*}
Conversely, for every integer $N\ge1$, every $T\ge1$, each activation $\sigma\in\mathscr A_{K_0}$ and every integer hidden depth bound $L\ge1$, the corresponding class $\mathcal N_\sigma(N,L,T)$ of scalar network outputs satisfies
\begin{equation*}
 \sup_{f\in\mathcal F}\inf_{\Psi\in\mathcal N_\sigma(N,L,T)}
    \omega_S(f-\Psi;r)\ge c\min\{r,h\}^\beta
 \qquad (0<r\le\pi).
\end{equation*}
Here $C_{d,\beta}>0$ depends only on $d,\beta$, and $c>0$ depends only on $d,\beta,L,K_0$. \revise{In the axial case both constants can be chosen independently of $d$ and $\bm p$.}
\end{corollary}
The \hyperref[sec:prove-increments]{proof in Section~\ref*{sec:derivations}} combines the uniform and seminorm bounds with Proposition~\ref{prop:cover}. One approximant attains the upper bound at all scales (Fig.~\ref{fig:v7-increment-scales}). The hardest target in the lower bound may depend on $r$.

\subsubsection*{Fields with imperfect symmetry}
\revise{Suppose $f\in\mathcal H^\beta$ and the oscillation of $f$ on every latitude about a fixed pole is at most $2\eta$, where $0\le\eta\le1$. The midpoint of the extreme values on each latitude defines a H\"older profile} whose axial approximation gives error at most $\eta+C_\beta B^{-\beta}$ (Proposition~\ref{prop:approx-axis}). When the width and fixed depth admit both constructions, the sharp order over this class with unrestricted outputs is (Corollary~\ref{cor:axial-defect})
\begin{equation*}
 \max\bigl\{B^{-\beta},\,\min\{\eta,B^{-\beta/d}\}\bigr\}.
\end{equation*}
\revise{Requiring the output to be axial instead gives order $\max\{B^{-\beta},\eta\}$ (Section~\ref{subsec:approx-axis}). For fixed $\eta>0$, axial outputs therefore incur a positive limiting error, whereas unrestricted outputs achieve vanishing error.} A particular field may admit a finer approximation by fitting its directional residual separately (Section~\ref{sec:axial-residual}).

\subsection{Related work}\label{sec:related}

The relevant benchmarks are angular resolution on the sphere, dimension reduction under symmetry, and the information a fixed graph can store in bounded parameters.

\subsubsection*{Angular resolution on the sphere}
Spherical harmonics organize approximation by angular frequency, and moduli of smoothness relate polynomial degree to error~\cite{AtkinsonHan2012,2013Approximation,2000Approximation,lorentz1966,lorentz2015constructive}. Scattered-data methods use zonal kernels at many centers~\cite{mhaskar1999approximation}, while filtered hyperinterpolation and radial basis methods accommodate distributed data~\cite{lin2021distributed,feng2023radial}. Hyperinterpolation for singular and oscillatory functions has also been studied~\cite{AnWu2024}. For Sobolev classes on compact Riemannian manifolds, the geodesic covering radius determines the order of the optimal uniform recovery error ~\cite{KriegSonnleitner2025}. Finite-bit representations of smooth spherical fields were studied in~\cite{MhaskarBits2005}. Here the network encodes samples in bounded parameters and retrieves them from Cartesian inputs. Section~\ref{sec:weaker} compares its angular resolution with that of spherical polynomials.

Neural approximation on spheres includes shallow networks on Sobolev classes~\cite{LinCaoXu2011}, deep convolutional networks~\cite{fang2020theory}, and regularity estimates for shallow networks on the circle~\cite{AvelinJulin2025}. Charts exploit intrinsic dimension on manifolds~\cite{shahamCloningerCoifman2018}, while sparse grids exploit mixed regularity~\cite{griebel2006sparse}. \revise{Since $d_S(\bm x,\bm y)\le(\pi/2)\|\bm x-\bm y\|_2$, a geodesic H\"older field extends to the ambient cube by the same extension formula as in Section~\ref{sec:caps}. Applying Proposition~\ref{prop:cube} in $d+1$ variables after rescaling gives the bound $\mathcal O_{d,\beta}(B^{-\beta/(d+1)})$. Our local charts use $d$ sample coordinates for inputs in $\mathbb R^{d+1}$ and yield the sharp order $B^{-\beta/d}$.}

\subsubsection*{Symmetry and the choice of input coordinates}
Group actions describe symmetries through orbits~\cite{Bronstein2021Geometric}. \revise{Flow representations of networks~\cite{liLinShen2023flows} yield universality results for functions invariant under specified permutations of the input coordinates~\cite{liLinShen2024invariants}.} Related results concern convolutional universality, downsampling and feature extraction~\cite{zhou2018distributed,Zhou2020,zhou2020downsampling,LiFengZhou2024}, and radial targets in Euclidean space~\cite{maoShiZhou2021radial}. In kernel regression on compact manifolds, the quotient dimension can determine the statistical gain from invariance~\cite{TahmasebiJegelka2023}.

\revise{An axial target is constant on every latitude about one prescribed pole. Superpositions of zonal basis functions centered at different points can approximate general spherical targets~\cite{mhaskar1999approximation}.} Angular regularity must be recovered from Cartesian height, especially near the poles. Other spherical models exploit geometry in classification, differential equations and operator learning~\cite{FengHuangZhou2023,lei2025solving,bonev2023spherical}. Meshfree differentiation and physics-informed networks use differential information~\cite{ling2018meshfree,pinns}. Our increment estimate applies even to targets without derivatives.

\begin{figure}[htbp]\centering
\ScaleFigure{v7-diffusion-profile}{\includegraphics[width=.806\linewidth]{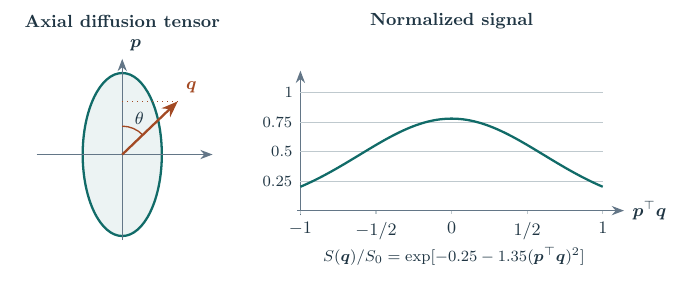}}
\caption{A single-fibre axial diffusion tensor gives an even angular response. The gradient direction is $\bm q$, the fibre axis is $\bm p$, and $S(\bm q)/S_0$ is the signal relative to its unweighted value.}\label{fig:v7-diffusion-profile}
\end{figure}

The diffusion model in Fig.~\ref{fig:v7-diffusion-profile} depends only on squared height. For signals that vary along a latitude, the mean minimizes mean squared error under uniform sampling, while the midpoint of the extremes minimizes uniform error (Proposition~\ref{prop:approx-axis}).

\subsubsection*{Fixed graphs and activation functions}
Classical surveys relate network expressivity to approximation theory~\cite{Pinkus1999acta,DeVore-Hanin-Petrova2021}. With a fixed graph, approximation power depends on the activation~\cite{pinkus1999,Ismailov2014}. \revise{With a suitable activation, one hidden unit suffices to approximate continuous univariate functions on a compact interval~\cite{Guliyev2016}. Other constructions restrict the input weights~\cite{Guliyev2018a,Guliyev2018b} or approximate arbitrarily long finite sequences of prescribed values with a fixed number of parameters~\cite{Yarosky2021}.} The elementary universal activation function (EUAF) gives uniform approximation on a cube with eleven hidden layers and width $36d(2d+1)$~\cite{zhang2022}. Its proof uses the superposition theorem~\cite{Kolmogorov1957}. Relevant developments include constructive versions~\cite{Sprecher1996,Sprecher1997,Braun-Griebel2009}, network interpretations~\cite{Nielsen1987,Kurkova1992}, outer-function regularity~\cite{schmidt2021}, and networks with learnable edge functions~\cite{liu2024kan}.

Periodic phase constructions draw on harmonic analysis and uniform distribution~\cite{Helson1983,Kuipers1974}, quantitative Kronecker--Weyl bounds and numerical number theory~\cite{bailleul2022,Hua1981}, and classical approximation arguments~\cite{polya2004problems}. Recent work studies parametric EUAFs~\cite{wang-zhang2024}, fixed-size Sobolev approximation~\cite{li2026sobolev} and frequency representation~\cite{zhang2026fourier}. Activation transfer can approximate ReLU networks on bounded sets with constant-factor increases in width and depth~\cite{ZhangLuZhao2024Diverse}. Within our DTA family the transfer is exact and uses the same parameters for every member.

\subsubsection*{Width, parameter magnitude and accuracy}
Quantitative approximation bounds for ReLU networks have been established for Lipschitz, smooth, Sobolev, and Besov function classes~\cite{Yarotsky2022,Lu-Shen-Yang-Zhang2021c,siegel2023sobolev,SHEN2022101,shen2020} and connect piecewise affine constructions to finite elements and nonlinear approximation~\cite{heLiXuZheng2020,Daubechies-DeVore-Foucart-Hanin-Petrova2022}. Other activations permit different width--depth tradeoffs~\cite{Shen-Yang-Zhang2021a,Shen-Yang-Zhang2021b,Zhang2020a}. Shallow-network rates and metric entropy depend on the dictionary and target regularity~\cite{siegelXu2022highorder,siegelXu2024sharp,MhaskarMao2024}. Coding bounds quantify the cost of parameter storage~\cite{bolcskeiGrohsKutyniokPetersen2019,Perekrestenko}.

The closest result gives the sharp DTA cube rate $[N^2\ln(eNT)]^{-\beta/d}$ in $L^p$ for \revise{$0<p<\infty$} at fixed depth, including $T=1$~\cite{LiShenYangZhang2026radius}. Its reader is accurate away from narrow transition strips. Even one such strip can contain a prescribed evaluation point, so a uniform estimate requires reliable readings there as well. \revise{A four-shift partition of unity was used in~\cite{Yarosky2021} to blend local readings. Here we combine shifted readings in $d$-dimensional charts with bounded-parameter decoding and a product approximation that vanishes whenever a mask factor is zero. This controls both the uniform error and the geodesic H\"older seminorm of the approximant at the stated budget.} In the axial case, polar-angle recovery gives the one-dimensional rate. Proposition~\ref{prop:family-overhead} makes both constructions common to the entire activation family.

\section{Proof strategy and derivation of the main theorems}\label{sec:reduction}
Section~\ref{sec:proof-strategy} explains the approximation scale. Section~\ref{sec:props} states the five propositions used in Section~\ref{sec:derivations} to prove the main results.

\subsection{Proof strategy}\label{sec:proof-strategy}
\begin{figure}[htbp]\centering
\ScaleFigure{proof-cells}{%
\begin{minipage}{.906\linewidth}\centering
\begin{minipage}[b]{.465\linewidth}\centering
\ScaleFigure{proof-cells-chart}{\includegraphics[width=.794\linewidth]{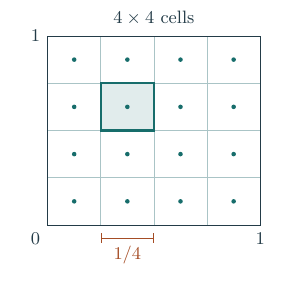}}\\[-2pt]
\small Two chart coordinates
\end{minipage}\hfill
\begin{minipage}[b]{.465\linewidth}\centering
\ScaleFigure{proof-cells-angle}{\includegraphics[width=.794\linewidth]{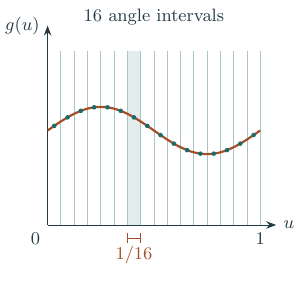}}\\[-2pt]
\small One polar angle
\end{minipage}
\end{minipage}}
\caption{\revise{Each marked center represents one quantized sample.} In a rescaled two-dimensional chart, sixteen cells give side length $1/4$. \revise{For the same number of samples} on the normalized polar-angle interval $u=\theta/\pi$, the spacing is $1/16$. The profile on the right is $g(u)=1/2+\sin(2\pi u)/8$.}\label{fig:proof-resolution}
\end{figure}

\begin{figure}[htbp]\centering
\ScaleFigure{sample-run-lookup}{\includegraphics[width=.748\linewidth]{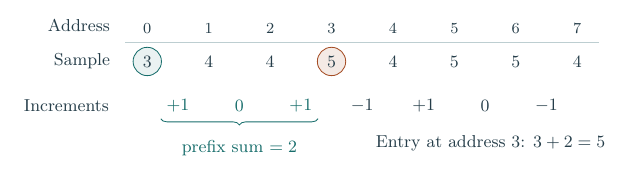}}
\caption{Recovering a rounded sample from a run of eight cells. The stored word records successive increments. To read address $3$, add the first three increments to the initial value. The prefix-sum table in Section~\ref{sec:integer-lookup} performs this operation in a fixed number of layers.}\label{fig:sample-run-lookup}
\end{figure}

Take a function on $[0,1]^k$ in the unit $\beta$-H\"older ball for the distance $\|\bm z-\bm w\|_\infty=\max_i|z_i-w_i|$, where $k\ge1$ is an integer and $0<\beta\le1$. With $H$ equal subdivisions per coordinate, the $H^k$ center values approximate the function within $H^{-\beta}$ on their cells (Fig.~\ref{fig:proof-resolution}). \revise{For $H^\beta<4$ the zero function suffices. Otherwise we use quantization step $1/(\lfloor H^\beta\rfloor-1)>H^{-\beta}$. With this choice,} each sample along a row is recovered from the initial value and the intervening increments in $\{-1,0,1\}$ (Fig.~\ref{fig:sample-run-lookup}). \revise{Under exact arithmetic, each entry of the reader's parameter matrix encodes a word of $\mathcal O(\ln(eNT))$ bits. The matrix has $\mathcal O(N)$ rows and $\mathcal O(N)$ columns (Section~\ref{sec:integer-lookup}).} This allows $H^k\asymp_k N^2\ln(eNT)$ cells and gives error of order $[N^2\ln(eNT)]^{-\beta/k}$.

Translated grids avoid unreliable readings near cell boundaries. Wherever two masks overlap, their readings differ by $\mathcal O(H^{-\beta})$ and the masks vary at speed $\mathcal O(H)$. The blended output thus has slope $\mathcal O(H^{1-\beta})$, which controls its H\"older seminorm below one cell width. Beyond that scale uniform accuracy suffices.

\revise{For general fields the grids lie in $d$-dimensional coordinate charts. For axial fields a single grid covers the polar-angle interval. An encoder recovers the angle from Cartesian height to within one grid spacing and controls angular variation even at the poles.} To prove optimality, we pack independent bumps in disjoint caps or latitude bands and compare their number with the covering number of the network class.

\subsection{Building blocks for the upper and lower bounds}\label{sec:props}
A \emph{pure DTA network} uses the unperturbed activation $\sigma_{0,0}$ in every hidden layer. We first transfer any such network to the whole activation family.

\begin{proposition}[Common realization for the activation family]\phantomsection\label{prop:family-overhead}
Fix $K_0>0$. Let $n,N,L$ be positive integers and let $T\ge1$.
\revise{Let $G$ be a graph with $n$ inputs, scalar output, hidden width at most $N$ and at most $L$ hidden layers. For each parameter vector $\bm\vartheta$ of $G$ with $\|\bm\vartheta\|_\infty\le T$, let $F_{\bm\vartheta}$ denote its output with activation $\sigma_{0,0}$.}
There is an absolute constant $C$ such that $G$ admits a replacement graph of hidden width at most $C(n+N)$ and hidden depth at most $C(L+1)$. \revise{The replacement graph depends only on $G$. For each such $\bm\vartheta$, there is a single parameter vector $\widetilde{\bm\vartheta}$ on the replacement graph with $\|\widetilde{\bm\vartheta}\|_\infty\le T$ that realizes $F_{\bm\vartheta}$ on $[-1,1]^n$ for every $\sigma\in\mathscr A_{K_0}$.}
\end{proposition}

Section~\ref{sec:dta-common} proves Proposition~\ref{prop:family-overhead} by canceling each periodic perturbation with a unit shift and replacing each pure gate by the resulting fixed circuit.

On $[0,1]^k$, let $[F]_\beta$ denote the H\"older seminorm for the maximum distance and let $\operatorname{Lip}(F)=[F]_1$. The unit ball is specified by $\|F\|_\infty\le1$ and $[F]_\beta\le1$.

\begin{proposition}[Stable uniform DTA approximation on a cube]\phantomsection\label{prop:cube}
For each integer $k\ge1$ there are positive integers $N_k,L_k$ depending only on $k$. For each integer $N\ge N_k$ there is an architecture with $k$ Cartesian inputs, hidden width at most $N$, at most $L_k$ hidden layers and activation $\sigma_{0,0}$.
For every $T\ge1$, $0<\beta\le1$ and every $f$ in the unit $\beta$-H\"older ball on $[0,1]^k$, write $h=[N^2\ln(eNT)]^{-1/k}$ for the nominal grid spacing. One can choose the parameters in $[-T,T]$ so that the scalar output $F$ satisfies
\begin{equation*}
 \|F-f\|_\infty\le C_{k,\beta}h^\beta,\qquad
 \operatorname{Lip}(F)\le C_{k,\beta}h^{\beta-1},\qquad [F]_\beta\le C_k.
\end{equation*}
The constants $C_{k,\beta}$ and $C_k$ depend only on their subscripts.
\end{proposition}

Section~\ref{sec:masks} proves Proposition~\ref{prop:cube} by blending translated readings. Applying it on spherical caps yields the following bound.

\begin{proposition}[Stable spherical approximation from Cartesian data]\phantomsection\label{prop:cap}
For each integer $d\ge1$ there are positive integers $N_d^{\mathrm{pure}},L_d^{\mathrm{pure}}$ depending only on $d$. For each integer $N\ge N_d^{\mathrm{pure}}$ there is an architecture with $d+1$ Cartesian inputs, hidden width at most $N$, at most $L_d^{\mathrm{pure}}$ hidden layers and activation $\sigma_{0,0}$. For every $T\ge1$, $0<\beta\le1$ and every $f$ in the unit geodesic H\"older class $\mathcal H^\beta$ on $\mathbb S^d$, parameters in $[-T,T]$ can be chosen so that the scalar output $\Phi$, restricted to $\mathbb S^d$, satisfies
\begin{equation*}
 \|f-\Phi\|_\infty\le C_{d,\beta}[N^2\ln(eNT)]^{-\beta/d},\qquad
 [\Phi]_{\beta,S}\le C_d .
\end{equation*}
The constants $C_{d,\beta}$ and $C_d$ depend only on their subscripts.
\end{proposition}

Section~\ref{sec:caps} proves Proposition~\ref{prop:cap} by dropping a coordinate bounded away from zero on each cap, giving a $d$-dimensional chart with bounded inverse distortion. For axial fields the only coordinate needed is polar angle, recovered from height by the next proposition.

\begin{proposition}[Polar angle encoder]\phantomsection\label{prop:polar}
There are absolute positive integers $N_{\mathrm{enc}},L_{\mathrm{enc}}$ and an absolute constant $C>0$ with the following property. For each integer $N\ge N_{\mathrm{enc}}$ there is a scalar-input architecture with activation $\sigma_{0,0}$, hidden width at most $CN$ and at most $L_{\mathrm{enc}}$ hidden layers. For each $T\ge1$, one can choose all parameters in $[-T,T]$ so that its scalar output $A:[-1,1]\to[0,1]$ satisfies
\begin{equation}\label{eq:polar-quality}
 \begin{aligned}
 \sup_{0\le\theta\le\pi}|A(\cos\theta)-\theta/\pi|
   &\le C[N^2\ln(eNT)]^{-1},\\
 \operatorname{Lip}_{[0,\pi]}(A\circ\cos)&\le C .
 \end{aligned}
\end{equation}
The Lipschitz constant in the second estimate is taken with respect to angular distance $|\theta-\theta'|$ on $[0,\pi]$.
\end{proposition}

Section~\ref{sec:polar-encoder} proves Proposition~\ref{prop:polar} using a finer height mesh near the poles. The two bounds in~\eqref{eq:polar-quality} control the accuracy and regularity of the resulting axial approximation. For the lower bounds, competitors may choose any admissible graph.

\begin{proposition}[Finite-budget lower bounds]\phantomsection\label{prop:cover}
Fix integers $d,L\ge1$, a H\"older exponent $0<\beta\le1$ and an activation $\sigma:\mathbb R\to\mathbb R$ with $|\sigma|\le M$ and Lipschitz constant at most $K$. For each integer $N\ge d+1$ and $T\ge1$, let $\mathcal N=\mathcal N_\sigma(N,L,T)$ be the class of scalar outputs on $\mathbb S^d$ of networks using all $d+1$ Cartesian inputs, activation $\sigma$, hidden width at most $N$, at most $L$ hidden layers and parameters in $[-T,T]$. For the full unit geodesic H\"older class set $(\mathcal F,k)=(\mathcal H^\beta,d)$. For its axially symmetric subclass about a prescribed pole $\bm p\in\mathbb S^d$, set $(\mathcal F,k)=(\mathcal Z_{\bm p}^\beta,1)$. With $h=[N^2\ln(eNT)]^{-1/k}$, both choices satisfy
\begin{equation*}
\begin{aligned}
 \sup_{f\in\mathcal F}\inf_{\Psi\in\mathcal N}\|f-\Psi\|_\infty&\ge c h^\beta,\\
 \sup_{f\in\mathcal F}\inf_{\Psi\in\mathcal N}\omega_S(f-\Psi;r)&\ge c\min\{r,h\}^\beta
 \qquad(0<r\le\pi).
\end{aligned}
\end{equation*}
Here $\omega_S(f-\Psi;r)$ measures the largest absolute error in an increment over a pair of points at geodesic distance at most $r$. The constant $c>0$ depends only on $d,\beta,L,M,K$ and is uniform in the prescribed pole. \revise{If $\sigma\in\mathscr A_{K_0}$ and $\mathcal F=\mathcal Z_{\bm p}^\beta$, both bounds hold for all $N\ge1$ with $c$ depending only on $\beta,L,K_0$.}
\end{proposition}

Section~\ref{sec:packing} proves Proposition~\ref{prop:cover} by comparing a packing of targets with a cover of the competing networks.

\subsection{Proofs of the main results}\label{sec:derivations}

\par\medskip\noindent\phantomsection\label{sec:prove-general}\textbf{Proof of Theorem~\ref{thm:general}.}
Let $C_{\mathrm{sim}}\ge1$ be the constant in Proposition~\ref{prop:family-overhead}, fix $0<\xi\le(2C_{\mathrm{sim}})^{-1}$, and set $n=\lfloor\xi N\rfloor$. Choose $W_d$ so that $N\ge W_d$ ensures $n\ge N_d^{\mathrm{pure}}$, $n\ge\xi N/2$ and $C_{\mathrm{sim}}(d+1)\le N/2$. Proposition~\ref{prop:cap} at width $n$, followed by the family transfer, gives a graph depending only on $d,N$, of width at most $C_{\mathrm{sim}}(d+1+n)\le N$ and depth at most $C_{\mathrm{sim}}(L_d^{\mathrm{pure}}+1)$. The transfer preserves the output, its seminorm and the parameter bound $T$. Since $n\asymp_\xi N$ and $\ln(eNT)=\ln(enT)+\ln(N/n)$, we have $n^2\ln(enT)\asymp_\xi N^2\ln(eNT)$ uniformly for $T\ge1$, proving the claimed rate.

\revise{This proves the theorem for $N\ge W_d$. Section~\ref{sec:linear-width} completes the proof for $N_d=\lceil C_*(d+1)\rceil\le N<W_d$ by evaluating the charts and grids in succession. The resulting fixed depth still depends only on $d$.}

\par\medskip\noindent\phantomsection\label{sec:prove-axial}\textbf{Proof of Theorem~\ref{thm:axial}.}
By Lemma~\ref{lem:zonal-quotient}, $f=g\circ\theta_{\bm p}$ for a profile with $[g]_{\beta,[0,\pi]}\le1$. Hence $v(u)=\pi^{-\beta}g(\pi u)$ belongs to the unit H\"older ball on $[0,1]$. At working width $n=\lfloor\xi N\rfloor$, for an absolute $0<\xi<1$ chosen below, take the encoder $A$ of Proposition~\ref{prop:polar} and the approximant $F$ to $v$ from Proposition~\ref{prop:cube}. Set $t=\bm p^\top\bm x$ and $\Phi_{\bm p}(\bm x)=\pi^\beta F(A(t))$. Inserting $v(A(t))$ gives
\begin{equation*}
 |\Phi_{\bm p}(\bm x)-f(\bm x)|
 \le \pi^\beta\bigl(\|F-v\|_\infty+
          |A(t)-\theta_{\bm p}(\bm x)/\pi|^\beta\bigr)
 \le C_\beta[n^2\ln(enT)]^{-\beta}.
\end{equation*}
This output is constant on each latitude. The polar angle is $1$-Lipschitz in geodesic distance, so the angular Lipschitz bound on $A\circ\cos$ and the seminorm estimate for $F$ imply $[\Phi_{\bm p}]_{\beta,S}\le C_\beta$.

First implement the composition with scalar input $t$. \revise{Since $A(t)\in[0,1]$, one hidden unit transmits $\sigma_{0,0}(A(t))=A(t)$ to the profile network with its original input weights. Duplicate the final features and a constant-one feature a fixed number of times to implement the factor $\pi^\beta$, including the scaled output bias, with all parameters in $[-T,T]$.} Apply Proposition~\ref{prop:family-overhead} before substituting $t=\bm p^\top\bm x$. \revise{Each first-layer form $at+c$ becomes $a\bm p^\top\bm x+c$, whose parameters remain in $[-T,T]$. The hidden depth is bounded by an absolute $L_{\rm ax}$ because both scalar modules and the transfer have absolute depth bounds.} Choose $\xi$ small enough to fit the transferred width in $N$ and $N_{\rm ax}$ large enough to meet both scalar width thresholds for $N\ge N_{\rm ax}$. With $N_{\rm ax}$ also large enough that $n\ge\xi N/2$, the width comparison in the preceding proof gives the asserted rate. A fully connected graph with these layer sizes works for every pole. In the common width range enlarge $N_d,L_d$ to cover the axial thresholds. Padding normalized signals on identity channels before transfer gives a common graph for both constructions.

\par\medskip\noindent\phantomsection\label{sec:prove-lower}\textbf{Proof of Theorem~\ref{thm:uniform-lower}.}
Every $\sigma\in\mathscr A_{K_0}$ is bounded by $2$ and has Lipschitz constant at most $1+K_0$. \revise{The last assertion of Proposition~\ref{prop:cover} gives the axial bound for all $N\ge1$. For general fields the proposition gives the result for $N\ge d+1$.} For $N<d+1$, enlarge the competing class to width $N'=d+1$. Since $N'/N\le d+1$, we have $(N')^2\ln(eN'T)\le C_d N^2\ln(eNT)$, which gives the same lower bound up to a dimension-dependent constant.

\par\medskip\noindent\phantomsection\label{sec:prove-increments}\textbf{Proof of Corollary~\ref{cor:sharp-increments}.}
The modulus $\omega_S(f-\Phi;r)$ is bounded by both $(1+[\Phi]_{\beta,S})r^\beta$ and $2\|f-\Phi\|_\infty$. Theorems~\ref{thm:general} and~\ref{thm:axial} therefore give the upper bound at all scales for the same output. Proposition~\ref{prop:cover}, with the preceding width comparison \revise{only for general fields}, gives the matching lower bound at each prescribed $r$.

%%%%%%%%%%%%%%%%%
\section{Common activation and stable cube approximation}
\label{sec:euclidean}
Section~\ref{sec:dta-common} recovers the unperturbed DTA from every activation in the family. Sections~\ref{sec:dta-transfer} and~\ref{sec:integer-lookup} construct a bounded-parameter network that reads a table of samples on a cube. Section~\ref{sec:masks} blends translated readings to control both uniform error and regularity.
\subsection{Exact gate recovery and the simulation cost}\label{sec:dta-common}
\begin{figure}[htbp]\centering
\ScaleFigure{dta-cancellation}{\includegraphics[width=.818\linewidth]{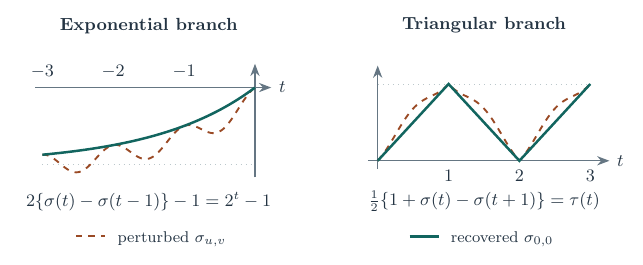}}
\caption{Translated differences cancel the periodic perturbations, recovering the exponential branch on the left and the triangular wave on the right. Dashed curves show the perturbed activation and solid curves the recovered branches.}\label{fig:dta-cancellation}
\end{figure}

Write $[z]_+=\max(z,0)$. Differences of evaluations at arguments one unit apart recover the two branches of DTA (Fig.~\ref{fig:dta-cancellation}).
\begin{lemma}[Recovering the two branches]\phantomsection\label{lem:dta-common}
A scalar-input network of absolute constant width and depth with affine output realizes $\sigma_{0,0}$ on $\mathbb R$ using any hidden activation $\sigma_{u,v}\in\mathscr A_{K_0}$ from~\eqref{eq:dta-family}. A single vector of parameters, bounded in magnitude by an absolute constant, works for all $K_0>0$ and all such activations.
\end{lemma}

\begin{proof}
Write $\sigma=\sigma_{u,v}$. Define the forward and backward readings by
\begin{equation*}
 D_+(t)=\tfrac12\{1+\sigma(t)-\sigma(t+1)\},\qquad
 D_-(t)=2\{\sigma(t)-\sigma(t-1)\}-1 .
\end{equation*}
For $t\geq0$, periodicity of $v$ and $\tau(t+1)=1-\tau(t)$ give
$D_+(t)=\tau(t)$. For $t\leq0$, periodicity of $u$ and
$2(2^t-2^{t-1})=2^t$ give $D_-(t)=2^t-1$. At $t=0$ the negative-branch
calculation uses $\sigma(0)=0=2^0-1-u(0)$.
On the positive half-line $\sigma(t)\geq\tau(t)\geq0$. On the negative half-line
$\sigma(t)\leq2^t-1<0$. Hence the identity
\begin{equation}
 \sigma_{0,0}(t)=\min\{[\sigma(t)]_+,[D_+(t)]_+\}
       -\min\{[-\sigma(t)]_+,[-D_-(t)]_+\}
 \label{eq:dta-common-gate}
\end{equation}
holds for all $t$. Indeed, on each half-line the minimum for the opposite branch vanishes, while the active minimum selects the magnitude of the recovered branch.

All operations after the first three evaluations of $\sigma$ act on a fixed
bounded interval, since $|\sigma|\leq2$. For every $R\geq1$ and $|z|\leq R$,
\begin{equation*}
 |z|=R D_+(2+z/R),\qquad z=2R D_+((z+R)/(2R))-R.
\end{equation*}
Here $\tau(2+z/R)=|z|/R$, and $\tau$ is the identity on $[0,1]$. Thus shifted evaluations and an affine readout implement absolute value and signed transmission. Using $[z]_+=(z+|z|)/2$ and $\min(a,b)=(a+b-|a-b|)/2$ in~\eqref{eq:dta-common-gate} completes the circuit. Each intermediate range is absolutely bounded, and each affine readout can be absorbed into the next preactivation.
\end{proof}

\noindent\textbf{Proof of Proposition~\ref{prop:family-overhead}.}
Suppose the original network has $n$ inputs, hidden width at most $N$, $L$ hidden layers and parameters in $[-T,T]$, with $T\ge1$. To prevent constant terms from accumulating across a wide layer, we give each replacement gate a linear readout.

For a fixed $R$ large enough to contain all local intermediate values, use
\begin{equation*}
 C_R(z)=2R D_+((z+R)/(2R))-R=z,\qquad
 H_R(z)=\tfrac12 C_R(z)+\tfrac{R}{2}D_+(2+z/R)=[z]_+ .
\end{equation*}
Both expressions are affine readouts of one layer of shifted evaluations. The constant term of the affine readout is zero for $C_R$ and independent of the argument for $H_R$. Write $s_0=\sigma(t)$ and compute $u_+=H_R(s_0)$, $v_+=H_R(D_+(t))$, $u_-=H_R(-s_0)$ and $v_-=H_R(-D_-(t))$. A final local layer realizes
\begin{equation*}
 C_R(u_+)-C_R(u_-)-H_R(u_+-v_+)+H_R(u_--v_-).
\end{equation*}
\revise{The two $H_R$ constants cancel, leaving a linear readout equal to $\sigma_{0,0}(t)$ by~\eqref{eq:dta-common-gate}.} Since $R$ is fixed, the circuit has absolute size and parameter bounds.

Give distinct original gates disjoint copies of the local features. Substituting these linear readouts into the next original layer bounds each merged coefficient by $C T$ for an absolute $C$. The new constant term is the sum of the original affine constant and a local translation. This bound also applies to the final affine output. For the input layer, first apply the local circuit at $x_j$ and $-x_j$ for each coordinate. Those circuits start with parameters of magnitude at most one. A further layer recovers $x_j=H_1(\sigma_{0,0}(x_j))-H_1(\sigma_{0,0}(-x_j))$ on $[-1,1]$, again with zero constant term in the readout.

To restore the parameter bound $T$, add the constant feature $\sigma(1)=1$ to every hidden layer. Replace each feature by a fixed number $J\ge C$ of identical copies. Divide each outgoing linear coefficient by $J$ and distribute each subsequent affine constant equally among the copies of the preceding constant feature. The first layer already obeys the bound. The depth is at most an absolute multiple of $L+1$ and the width at most an absolute multiple of $\max\{n,N\}+1$. The construction uses the same parameters throughout the activation family.
\par\medskip

\subsection{A table reader and bounded affine interfaces}\label{sec:dta-transfer}
We now use $\sigma=\sigma_{0,0}$ and transfer the finished network by Proposition~\ref{prop:family-overhead}. A table reader encodes samples on an $H$-by-$\cdots$-by-$H$ grid in its parameters. It returns a constant on a prescribed part of each cell, leaving room for a continuous transition near the cell boundary. We use the maximum metric $\|\bm z-\bm w\|_\infty=\max_i|z_i-w_i|$ on the cube.

\begin{lemma}[Readings on the interiors of grid cells]\phantomsection\label{lem:dta-interiors}
For every integer $k\ge1$ there are a positive integer $n_k$ and
constants $c_k,C_k>0$ depending only on $k$. For each integer $n\ge n_k$
and each $T\ge1$, a power of two $H$ can be chosen such that
\begin{equation}\label{eq:explicit-reader-grid}
 c_k n^2\ln(enT)\le H^k\le n^2\ln(enT).
\end{equation}
Let $0<\beta\le1$, and let $u:[0,1]^k\to[-1,1]$ satisfy
$|u(\bm z)-u(\bm w)|\le\|\bm z-\bm w\|_\infty^\beta$ for all
$\bm z,\bm w\in[0,1]^k$. There is a network with activation
$\sigma_{0,0}$, hidden width at most $C_kn$, at most $C_k$ hidden
layers and all parameters in $[-T,T]$ whose scalar output
$D_u:[0,1]^k\to[-1,1]$ has the following property.
For each cell index $\bm j\in\{0,\ldots,H-1\}^k$, $D_u$ is constant on
the open half-cell
\begin{equation*}
 \{\bm z\in[0,1]^k:0<Hz_i-j_i<1/2,\ 1\le i\le k\}
\end{equation*}
and satisfies $|D_u(\bm z)-u(\bm z)|\le C_k H^{-\beta}$ there.
\end{lemma}
Section~\ref{sec:integer-lookup} proves the lemma using bounded affine maps and triangular waves. To realize a large gain even at $T=1$, we distribute it across copies of the same signal.
Assume $n\ge2$ and encode all incoming signals in $[0,1]$. A signed unit signal $v$ may be carried as $(1+v)/2$ on the identity interval of $\sigma$. Suppose an affine row $r$ in at most $Cn$ bounded signals has coefficients bounded by $(enT)^D$, for fixed $C,D$. Whenever $|r|\le J$ on the required domain, for fixed $J\ge1$, its normalized value $(1+r/J)/2$ can be obtained using $\mathcal{O}_{C,D,J}(n)$ units in a bounded number of layers, with all parameters bounded in magnitude by $T$. Indeed, put $q=\lfloor nT\rfloor$. Since $q\ge2$ and $q\ge nT/2$, take an integer $m$ depending only on $C,D,J$ so large that $M=q^m$ dominates four times the sum of the absolute affine coefficients, including the constant term after substitution of the encodings. First form $(1+r/(JM))/2$ on the identity interval. Amplify the centered value $m$ times by the map $v\mapsto qv-(q-1)/2$. All intermediate values are in $[0,1]$. Each amplification sums $n$ identical copies with linear coefficients $q/n\le T$. Copies of the constant one supply the offset. All layers have the indicated size. If instead $r\ge0$ is an affine phase as large as $(enT)^{\mathcal{O}(1)}$, first form $r/M\in[0,1]$ and use $m$ wave stages of gain $q$. Since $\tau(q\tau(t))=\tau(qt)$ for integer $q$, the result is exactly $\tau(r)$. Fixed affine constants in the initial layers can be supplied by a preparatory layer carrying constants and normalized inputs.

\subsection{Integer lookup and the proof of Lemma~\ref{lem:dta-interiors}}\label{sec:integer-lookup}
Sections~\ref{sec:integer-addresses}, \ref{sec:digit-lookup} and~\ref{sec:sample-storage} construct the integer address, retrieve its digit and encode neighboring samples, respectively. Throughout, $n$ is the width scale and $T\ge1$ the parameter bound.

\subsubsection{Addresses and integer division}\label{sec:integer-addresses}
Let $J_{\rm grid}=H^k$ be the total number of cells. On the first half of an interval, $Ht=j+u$ with $0\le u\le1/2$, the formula $S_H(t)=Ht-\tau(2Ht)/2$ gives exactly $j$. For any $t\in[0,1]$ it gives a value in $[0,H]$. Consequently
\begin{equation*}
 z_{\rm addr}=\sigma_{0,0}\!\left(J_{\rm grid}^{-1}\sum_{i=1}^k H^{i-1}S_H(x_i)\right)
\end{equation*}
belongs to $[0,1]$ since its input is nonnegative. On a reliable half-cell the input equals $s/J_{\rm grid}$ with $s=\sum_iH^{i-1}j_i$, so the activation returns this normalized address.

We also need the quotient and remainder of an integer address. Suppose the input is the normalized address $z_{\rm addr}=t/P$, where $0\le t<P$ is an integer. For an integer $1\le D\le P$, put $s=Pz_{\rm addr}/D$, $J_{\rm quo}=\lceil P/D\rceil$ and $\eta_{\rm div}=1/(2D)$. Form
\begin{equation*}
 v=\sigma_{0,0}\!\left(\tau(s)+\tfrac12+
        \frac{\tau(s+\eta_{\rm div})-\tau(s)}{2\eta_{\rm div}}\right).
\end{equation*}
Write $s=q+u$ with integer $q$ and $0\le u\le1-1/D$. The slope of $\tau$ on $[s,s+\eta_{\rm div}]$ is $(-1)^q$, so the preactivation is $1+u$ for even $q$ and $1-u$ for odd $q$. Hence $v=1-u$ and
\begin{equation}\label{eq:v11-integer-division}
 (s-1+v)/J_{\rm quo}=\lfloor t/D\rfloor/J_{\rm quo},
 \qquad 1-v=(t\bmod D)/D.
\end{equation}
For $z_{\rm addr}\in[0,1]$, the Lipschitz bound on $\tau$ puts the preactivation in $[0,2]$. Clipping the two outputs to $[0,1]$ preserves the integer readings. Section~\ref{sec:dta-transfer} implements these stages whenever $P,H$ grow at most polynomially in $nT$.

\subsubsection{Recovering a digit from a bounded network parameter}\label{sec:digit-lookup}
Consider a list of integers $a_0,\ldots,a_{P-1}$ in $[0,V]$, where $P,V$ are positive integers. Let $n\ge2$ be the integer width scale and $T\ge1$ the parameter bound. Put $x=nT$ and define
\begin{equation*}
 m=\lceil P/n^2\rceil,\qquad g=\lceil\log_2(8(V+1))\rceil,
 \qquad G=2^g,\qquad A=gm .
\end{equation*}
Assume $P\le(ex)^D$ and $A\le D\ln(ex)$ for fixed $D$. We construct a network of width $\mathcal O_D(n)$, depth $\mathcal O_D(1)$ and parameter bound $T$ whose output belongs to $[0,1]$ and equals $a_s/V$ at each address $s/P$, $0\le s<P$.

Pad the list with zeros to length $P'=n^2m$. Store one group of $m$ digits in each entry of an $n$-by-$n$ parameter matrix, for $0\le i,j<n$, using
\begin{equation*}
 M_{ij}=\sum_{r=0}^{m-1}(1+a_{(in+j)m+r})G^r,\qquad
 \ell_{ij}=A^{-1}\log_2 M_{ij}\in[0,1].
\end{equation*}
Rescale $s/P$ to $s/P'$. Dividing first by $m$ and then dividing the quotient by $n$, as in \eqref{eq:v11-integer-division}, gives the normalized indices $i/n,j/n,r/m$ of the desired record. Use the row selectors $h_a(u)=(1-|u-a|)_+$, $0\le a<n$. After computing $d_b=\sum_a \ell_{ab}h_a(i)$ for each $b$, select the column by
\begin{equation*}
 \ell_{\rm sel}=\sum_b (d_b+h_b(j)-1)_+ .
\end{equation*}
At integer indices this equals $\ell_{ij}$. At arbitrary indices, the row hats sum to at most one, so $0\le d_b\le1$. Then $(d_b+h_b(j)-1)_+\le h_b(j)$, and summing over $b$ gives $0\le\ell_{\rm sel}\le1$.
To bound the width, compute $\bar h_a(u)=h_a(u)/n=(1/n-|u/n-a/n|)_+$ using $|z|=\sigma_{0,0}(2+z)$ on $[-1,1]$ and $z_+=(z+|z|)/2$. In these normalized coordinates the two selections become
\begin{equation*}
 \bar d_b=\sum_a\ell_{ab}\bar h_a(i),\qquad
 \ell_{\rm sel}/n=\sum_b\bigl(\bar d_b+\bar h_b(j)-1/n\bigr)_+ .
\end{equation*}
All $n$ columns are computed in parallel with $\mathcal O(n)$ channels. Only the final scalar $\ell_{\rm sel}/n$ needs amplification.

To recover the digit, compute
\begin{equation*}
 E=\sigma_{0,0}(A\ell_{\rm sel}-A(r/m)-A-g),\qquad v=\sigma_{0,0}\bigl(2^{A+1}(1+E)\bigr).
\end{equation*}
The first argument is nonpositive. At an integer address exponentiation gives $v=\tau(2M_{ij}/G^{r+1})$. Digits above position $r$ contribute an even integer, a period of $\tau$. The remaining phase is $2(1+a_s+\rho)/G$, where $0\le\rho\le (V+1)/(G-1)<1/2$ is the contribution of lower digits. Since $G\ge8(V+1)$, the remaining phase lies in $[0,1]$, so $y=Gv/2=1+a_s+\rho$ and $y-\tau(2y)/2=1+a_s$. Subtract one, divide by $V$ and clip to $[0,1]$. \revise{Explicitly, form $z=v/2-\tau(Gv)/(2G)-1/G$, clip $z$ to $[0,V/G]$ and multiply by $G/V$. This avoids transmitting the potentially large $y$ at unreliable addresses.}

\revise{Each integer $M_{ij}$ encodes a word of at most $A$ bits. The integer addresses select the associated real coefficients $\ell_{ij}$ in exact arithmetic.} Since $A=\mathcal O_D(\ln(ex))$, the negative exponential preactivation has coefficients of order at most $nT$ and uses $\mathcal O_D(n)$ copies of its inputs and the constant one. The phase factor $2^{A+1}$, padded length $P'$ and base $G$ are polynomial in $nT$ with degrees depending only on $D$. Section~\ref{sec:dta-transfer} therefore gives the stated width, depth and parameter bound, including $T=1$.

\subsubsection{Storing neighboring H\"older samples}\label{sec:sample-storage}
\noindent\textbf{Proof of Lemma~\ref{lem:dta-interiors}.}
Take the largest dyadic $H\le [n^2\ln(enT)]^{1/k}$, so the cell count satisfies $J_{\rm grid}=H^k\asymp_k n^2\ln(enT)$. If $H^\beta<4$, the zero function already has error $\mathcal{O}(H^{-\beta})$. Otherwise choose $K_{\rm samp}=\lfloor H^\beta\rfloor-1$ as the sample quantization scale. At each cell address $s$, round $K_{\rm samp}$ times the cell-center value to its nearest integer $a_s$. Successive cells along the first coordinate within a row give rounded values differing by at most one, because the corresponding unrounded difference is at most $K_{\rm samp}H^{-\beta}<1$.

Split each row into runs of length $b$, the largest power of two satisfying
\begin{equation*}
 b\le \max\{1,(\log_2 K_{\rm samp})/8\}.
\end{equation*}
Then $b$ divides $H$ and $b\asymp\ln(eK_{\rm samp})$. Each run is determined by its initial value and its $b-1$ differences, a word on the three symbols $-1,0,1$. Store the initial value shifted by $K_{\rm samp}$ and the base-three word number in two lists of length $J_{\rm grid}/b$. A third list, shared across targets, stores, at address $bw+r$, the sum of the first $r$ differences in word $w$, shifted by $b$, for $0\le r<b$. It has length $b3^{b-1}$. For $b\ge2$ the choice of $b$ gives $b^2 3^{b-1}\le16^b\le K_{\rm samp}\le J_{\rm grid}$, so all three lengths are at most $J_{\rm grid}/b$ and their entries are $\mathcal{O}(K_{\rm samp})$. For $b=1$ only the first list is needed.

For each list the bit count per digit is $g=\mathcal{O}(b)$ and the group size is $m=\mathcal{O}(1+J_{\rm grid}/(bn^2))$. Thus
\begin{equation*}
 A=\mathcal{O}\bigl(b+J_{\rm grid}/n^2\bigr)=\mathcal{O}(\ln(enT)),
\end{equation*}
since $K_{\rm samp}\le J_{\rm grid}\le n^2\ln(enT)$. The address lengths are polynomial in $nT$, so Section~\ref{sec:digit-lookup} applies to all three lists. Divide the cell index by $b$ to obtain the run and offset $r$. \revise{For $b\ge2$ set $Q=3^{b-1}$ and use digit bounds $2K_{\rm samp},Q-1,2b$ for the three lists. The word reading $v_{\rm word}=w/(Q-1)$ and the normalized offset $r/b$ give the third address
\begin{equation*}
 \frac{bw+r}{bQ}=\left(1-\frac1Q\right)v_{\rm word}+\frac1Q\left(\frac rb\right) .
\end{equation*}
This convex combination stays in $[0,1]$ even for unreliable readings. If $v_{\rm init},v_{\rm pre}$ denote the normalized initial and prefix readings, then at a reliable address
\begin{equation*}
 \frac{a_s}{K_{\rm samp}}=2v_{\rm init}-1+\frac{b}{K_{\rm samp}}(2v_{\rm pre}-1).
\end{equation*}
The right-hand side remains in $[-2,2]$ because $b\le K_{\rm samp}$. For $b=1$ use only the initial reading with digit bound $2K_{\rm samp}$ and return $2v_{\rm init}-1$.} The rounding error is at most \revise{$1/(2K_{\rm samp})\le H^{-\beta}$}, and the variation within the cell is at most $H^{-\beta}$. Clipping to $[-1,1]$ preserves the resulting bound. The three lookups and $k$ coordinate addresses use width $\mathcal O_k(n)$, depth $\mathcal O_k(1)$ and parameter bound $T$.
\par\medskip

\subsection{Masked readings and the proof of Proposition~\ref{prop:cube}}\label{sec:masks}
The four-shift partition of unity in~\cite{Yarosky2021} blends local readings on translated grids. Here each mask vanishes wherever its reader can change rapidly. On an overlap the readings differ by $\mathcal O(H^{-\beta})$, and the masks have slope $\mathcal O(H)$. These bounds yield the required slope estimate of order $H^{1-\beta}$.
\begin{proof}
Set $n=\lfloor N/C_k\rfloor$ for a sufficiently large constant $C_k$. Increase the minimum admissible width, depending only on $k$, so that Lemma~\ref{lem:dta-interiors} gives $H\ge4$. Let $\bm{1}$ denote the vector of $k$ ones. Put $\bm{y}=\bm{1}/4+\bm{x}/2$, $I=\{0,1/4,1/2,3/4\}$ and $\bm{z}_{\bm{\nu}}=\bm{y}+\bm{\nu}/H$ for $\bm{\nu}\in I^k$. Each $\bm{z}_{\bm{\nu}}$ lies in the unit cube. Let $\bm{\Pi}$ clip coordinates to $[0,1]$ and take the table target
\begin{equation*}
 u_{\bm{\nu}}(\bm{z})=\tfrac12 f\bigl(\bm{\Pi}(2\bm{z}-\bm{1}/2-2\bm{\nu}/H)\bigr).
\end{equation*}
Coordinate clipping is nonexpansive, so $[u_{\bm\nu}]_\beta\le 2^{\beta-1}\le1$. Its supremum norm is at most $1/2$, and $u_{\bm{\nu}}(\bm{z}_{\bm{\nu}})=f(\bm{x})/2$. Supply $\bm{z}_{\bm{\nu}}$ to its table network as an activated unit signal, so the next affine map uses the original coefficients. Let $D_u$ denote the bounded reader for $u$ from Lemma~\ref{lem:dta-interiors}. Write $v_{\bm{\nu}}=(1+D_{u_{\bm{\nu}}}(\bm{z}_{\bm{\nu}}))/2$ and $v_*=(1+f(\bm{x})/2)/2$.

For $t\ge0$ use the mask
\begin{equation*}
 a(t)=\tau\bigl(2t+1-\tau(2t+1)\bigr).
\end{equation*}
Writing $t=j+s$, $j\in\mathbb Z$ and $0\le s<1$, it equals $4s$ on $[0,1/4]$, $2-4s$ on $[1/4,1/2]$ and zero on $[1/2,1)$. Hence the four quarter translates sum to one, as illustrated in Fig.~\ref{fig:shifted-majority}.
Put $a_{\bm\nu,i}=a(Hz_{\bm\nu,i})$ and $A_{\bm\nu}=\prod_i a_{\bm\nu,i}$. All wave phases are nonnegative and of order at most $H$. \revise{The product masks sum to one and vanish wherever the corresponding address is unreliable.} On $A_{\bm\nu}>0$, $v_{\bm\nu}$ is locally constant and $|v_{\bm\nu}-v_*|\le C H^{-\beta}$. Each $a_{\bm\nu,i}$ is $\mathcal O(H)$-Lipschitz.

\begin{figure}[htbp]\centering
\ScaleFigure{shifted-majority}{\includegraphics[width=.818\linewidth]{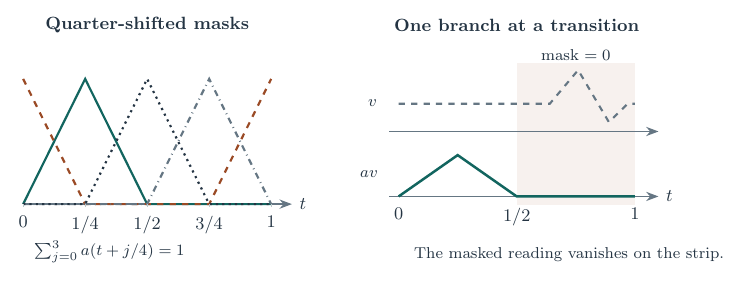}}
\caption{The four translated masks sum to one (left). A mask vanishes where its reader can change rapidly, making the corresponding network contribution zero throughout the shaded strip (right).}\label{fig:shifted-majority}
\end{figure}

The following zero-preserving approximation to multiplication uses the exponential half of DTA. For $0<\lambda\le1$, an integer $m\ge1$ and $\bm{u}\in[0,1]^m$, let
\begin{equation*}
 E_\lambda(s)=\frac{1-e^{-\lambda s}}{\lambda},\quad
 P_{\lambda,m}(\bm{u})=\prod_{i=1}^m E_\lambda(u_i)
 =\lambda^{-m}\sum_{J\subseteq\{1,\ldots,m\}}(-1)^{|J|}
 \exp\!\left(-\lambda\sum_{j\in J}u_j\right).
\end{equation*}
Since $E_\lambda(0)=0$, the product is exactly zero when any mask vanishes. Each exponential is one plus a DTA unit at preactivation $-(\lambda/\ln 2)\sum_{j\in J}u_j$. A constant number of copies implements $1/\ln 2$ when needed. Centered amplification implements the bounded readout whenever $\lambda^{-1}$ is polynomial in $nT$. Since $E'_\lambda(s)=e^{-\lambda s}$, we have $0\le E_\lambda(s)\le s$ and $\|E_\lambda-\mathrm{id}\|_{C^1([0,1])}\le C\lambda$. Comparing one factor at a time bounds the errors in the product and each first partial derivative by $C_m\lambda$.

Take $\lambda=H^{-1}$, and form
\begin{equation*}
 V(\bm{x})=\sum_{\bm{\nu}\in I^k}P_{\lambda,k+1}(a_{\bm{\nu},1},\ldots,a_{\bm{\nu},k},v_{\bm{\nu}}).
\end{equation*}
It lies in $[0,1]$ since each term is at most $A_{\bm{\nu}}v_{\bm{\nu}}$. The comparison with $\sum_{\bm{\nu}} A_{\bm{\nu}}v_{\bm{\nu}}$ and then $v_*$ shows $|V-v_*|\le C_k(H^{-1}+H^{-\beta})$. For the derivative estimate, restrict to any line segment parametrized at unit speed in the maximum norm. All factors and summands are Lipschitz on this segment for the particular finite network. A summand and $A_{\bm{\nu}}$ have derivative zero almost everywhere on $\{A_{\bm{\nu}}=0\}$, because the summand vanishes there. On $A_{\bm{\nu}}>0$, the local constancy of $v_{\bm{\nu}}$ and the partial derivative estimate just proved bound the difference of the summand's derivative from $v_{\bm{\nu}} A_{\bm{\nu}}'$ by $C_k\lambda H$. At common differentiability points, $\sum_{\bm{\nu}} A_{\bm{\nu}}'=0$ allows us to subtract the scalar $v_*(\bm x)$ from each active reading without differentiating $v_*$. Thus
\begin{equation*}
 |V'|\le \sum_{\bm{\nu}:A_{\bm{\nu}}>0}|A_{\bm{\nu}}'||v_{\bm{\nu}}-v_*|+C_k\lambda H
 \le C_k H^{1-\beta}.
\end{equation*}
Integration gives $\operatorname{Lip}(F)\le C_k H^{1-\beta}$ for $F=4V-2$, and the value estimate gives $\|F-f\|_\infty\le C_k H^{-\beta}$. For pairs at distance $r\le H^{-1}$ the slope bound gives a difference at most $C_k r^\beta$. For $r>H^{-1}$ use $|F(\bm x)-F(\bm y)|\le r^\beta+2\|F-f\|_\infty$. Hence $[F]_\beta\le C_k$. \revise{The constant is uniform in $\beta$ since the reader error is at most $4H^{-\beta}$ in both cases of Lemma~\ref{lem:dta-interiors} and $H^{-1}\le H^{-\beta}$.}

There are only finitely many masks, product terms and branches for fixed $k$. Since $H^k\le n^2\ln(enT)$ grows at most polynomially in $nT$, all additional phases and bounded affine readouts are implemented by the gain construction of Section~\ref{sec:dta-transfer}. The resulting width is $\mathcal{O}_k(n)$, and the depth depends only on $k$. Padding with identity channels on normalized signals gives a common graph. Choosing the constant in $n=\lfloor N/C_k\rfloor$ to fit this width gives $n^2\ln(enT)\asymp_k N^2\ln(eNT)$. By~\eqref{eq:explicit-reader-grid} the two grid estimates therefore give the stated budget bounds.
\end{proof}

\section{Spherical coordinates used by the two constructions}\label{sec:spherical}
Section~\ref{sec:caps} approximates general fields in cap coordinates. For axial fields, Sections~\ref{sec:zonal-dta} and~\ref{sec:polar-encoder} identify the angular coordinate and recover it from Cartesian height.
\subsection{The cap construction and the proof of Proposition~\ref{prop:cap}}\label{sec:caps}

\begin{figure}[htbp]\centering
\ScaleFigure{cap-projection}{\includegraphics[width=.818\linewidth]{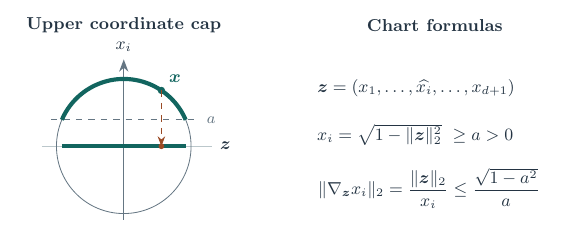}}
\caption{On the left, deleting the $i$th coordinate projects the upper cap $x_i\ge a>0$ into $\mathbb R^d$. The chart formula on the right recovers the missing coordinate with bounded derivative. The network takes the projection as input.}\label{fig:cap-projection}
\end{figure}

\begin{proof}
Let $f\in\mathcal H^\beta$, let $N,T$ be admissible in Proposition~\ref{prop:cap}, and set $h=[N^2\ln(eNT)]^{-1/d}$. Put $b=(d+1)^{-1/2}$ and $a=b/2$. On each cap $sx_i\ge a$ ($1\le i\le d+1$, $s=\pm1$), delete $x_i$ to obtain $\bm z=\bm x_{\widehat i}$ in the ball $\|\bm z\|_2\le\sqrt{1-a^2}$. The inverse chart $X$ inserts $s\sqrt{1-\|\bm z\|_2^2}$ in position $i$ (Fig.~\ref{fig:cap-projection}). For each unit vector $\bm w\in\mathbb R^d$,
\begin{equation*}
 \|DX(\bm z)\bm w\|_2^2
   =1+\frac{(\bm z^\top\bm w)^2}{1-\|\bm z\|_2^2}
   \le \frac{1}{1-\|\bm z\|_2^2}\le a^{-2}.
\end{equation*}
Lifting the segment from $\bm z$ to $\bm z'$ bounds the geodesic distance by $a^{-1}\|\bm z-\bm z'\|_2$. Thus $g=f\circ X$ has absolute value at most one and maximum-metric H\"older constant $C_d$ independent of $\beta$. Extend $g$ to $[-1,1]^d$ by clipping $\inf_{\bm u}\{g(\bm u)+C_d\|\bm z-\bm u\|_\infty^\beta\}$ to $[-1,1]$, with the infimum over the chart ball. The H\"older inequality gives equality with $g$ on the ball, and subadditivity of $t^\beta$ preserves its seminorm bound throughout the cube.

Rescale each cube to $[0,1]^d$ and divide its target by $2C_d$. Apply Proposition~\ref{prop:cube} with a fixed fraction of the total width. Restore the factor $2C_d$ and clip the output to $[-1,1]$, obtaining $G_{i,s}(\bm{z})$ with uniform error $C_{d,\beta}h^\beta$ throughout its cap and global Lipschitz bound $C_{d,\beta}h^{\beta-1}$ on the entire coordinate cube. Define the continuous penalty
\begin{equation*}
 \chi_{\rm cap}(t)=3\min\{1,\max\{0,(b-t)/(b-a)\}\},\qquad
 \Phi(\bm{x})=\max_{i,s}\{G_{i,s}(\bm{x}_{\widehat i})-\chi_{\rm cap}(sx_i)\}.
\end{equation*}
At least one signed coordinate exceeds or equals $b$, giving a zero penalty and a score at least $f(\bm x)-C_{d,\beta}h^\beta$. Scores from caps containing $\bm x$ are at most $f(\bm x)+C_{d,\beta}h^\beta$, and all others are at most $-2$. This proves the uniform bound. Coordinate projection contracts geodesic distance. The cube seminorm estimate and the Lipschitz penalty on a sphere of diameter $\pi$ give every score a geodesic $\beta$-H\"older bound $C_d$, which their maximum inherits.

\revise{The network uses the projected coordinates for the chart and $sx_i$ for its penalty.} The inverse charts and extensions specify its table values. For $|u|\le R$, the identity $|u|=R\tau(2+u/R)$ implements maxima, minima and clipping of bounded signals. The bounded interfaces of Section~\ref{sec:dta-transfer} implement the dimension-dependent factors by copying or centered amplification. These operations cost fixed depth and a width factor depending only on $d$, even at $T=1$.
\end{proof}

\subsection{The quotient metric along a meridian}\label{sec:zonal-dta}
For the stabilizer $\mathrm G_{\bm p}$ defined in Section~\ref{sec:model}, each orbit is a latitude, including the singleton poles. The distance between two such orbits is exactly their angular separation.

\begin{lemma}[The meridional quotient]\phantomsection\label{lem:zonal-quotient}
Fix an integer $d\ge1$, a pole $\bm p\in\mathbb S^d$ and $0<\beta\le1$.
Write $\theta_{\bm p}(\bm x)=d_S(\bm p,\bm x)$ for the polar angle.
Composition $g\mapsto g\circ\theta_{\bm p}$ maps the real
$\beta$-H\"older functions on $[0,\pi]$ bijectively onto the real
$\beta$-H\"older functions on $\mathbb S^d$ that are constant on each
latitude about $\bm p$. It preserves the supremum norm and the
$\beta$-H\"older seminorm for the ordinary distance on the interval and
the geodesic distance $d_S$ on the sphere. In fact, writing $f=g\circ\theta_{\bm{p}}$,
\begin{equation*}
 \sup_{\substack{\bm x,\bm y\in\mathbb S^d\\ d_S(\bm{x},\bm{y})\le r}}|f(\bm{x})-f(\bm{y})|
 =\sup_{|a-b|\le r,\ a,b\in[0,\pi]}|g(a)-g(b)|,\qquad 0<r\le\pi .
\end{equation*}
\end{lemma}

\begin{proof}
A field constant on each latitude has a unique profile $g$ because $\theta_{\bm p}$ takes every value in $[0,\pi]$. Surjectivity gives equality of supremum norms, and the reverse triangle inequality gives
$|\theta_{\bm p}(\bm x)-\theta_{\bm p}(\bm y)|\le d_S(\bm x,\bm y)$.
Conversely, for a unit vector $\bm w\perp\bm p$, the meridian $\bm x(a)=\bm p\cos a+\bm w\sin a$ realizes
$d_S(\bm x(a),\bm x(b))=|a-b|$. These comparisons give equality of the moduli at every scale and hence of the H\"older seminorms.
\end{proof}
\subsection{Recovering the polar angle from Cartesian height}
\label{sec:polar-encoder}

\begin{figure}[htbp]\centering
\ScaleFigure{polar-speed}{\includegraphics[width=.7690\linewidth]{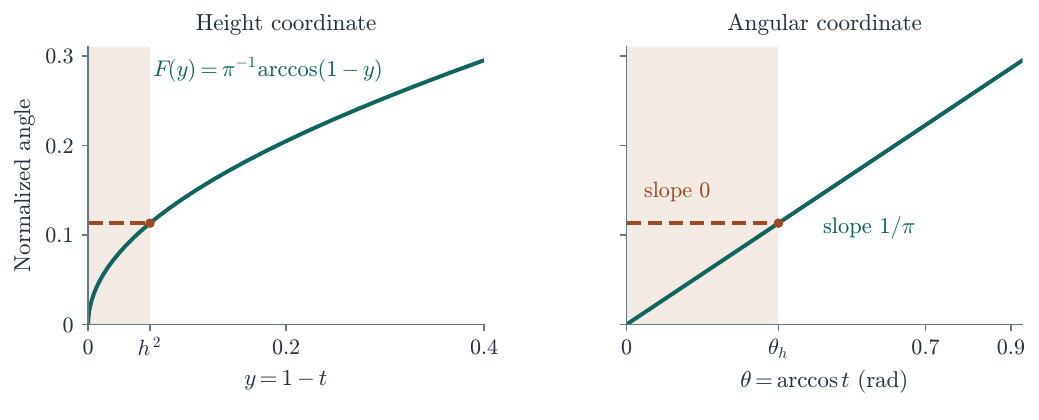}}
\caption{Flattening a northern cap for $h=1/4$. The left plot uses height deficit $y=1-t$, with cutoff $h^2$. The right uses angle $\theta$, with cutoff $\theta_h=\arccos(1-h^2)$. In the shaded cap the dashed constant replaces the exact solid curve, changing its value by at most $\theta_h/\pi=\mathcal{O}(h)$. The angular slope of the flattened curve is $0$ inside the cap and $1/\pi$ beyond it.}\label{fig:polar-speed}
\end{figure}

Near a pole, a height deficit $y$ corresponds to angle $\arccos(1-y)\sim\sqrt{2y}$. A height interval of length $h^2$ therefore suffices for angular accuracy $\mathcal O(h)$ at the pole (Fig.~\ref{fig:polar-speed}). The encoder must achieve this accuracy while keeping its angular Lipschitz constant bounded.

\Needspace{5\baselineskip}
\noindent\textbf{Proof of Proposition~\ref{prop:polar}.}\nopagebreak[4]

\paragraph*{Step 1. Height intervals and Taylor data.}
For the given integer width scale $N$ and parameter bound $T\ge1$, set $h=[N^2\ln(eNT)]^{-1}$. On one hemisphere set $y=1-|t|$ and
$F(y)=\pi^{-1}\arccos(1-y)$, $0\le y\le1$. Then
$F'(y)=1/(\pi\sqrt{y(2-y)})$. For each integer $j\ge1$, Leibniz's rule applied to $y^{-1/2}(2-y)^{-1/2}$ gives $|F^{(j)}(y)|\le C_j y^{1/2-j}$ on $(0,1]$. The second factor and its derivatives are bounded there. Integrating $F'$ from zero gives $F(y)=\mathcal{O}(\sqrt y)$.

\begin{figure}[htbp]\centering
\ScaleFigure{polar-taylor}{\includegraphics[width=.818\linewidth]{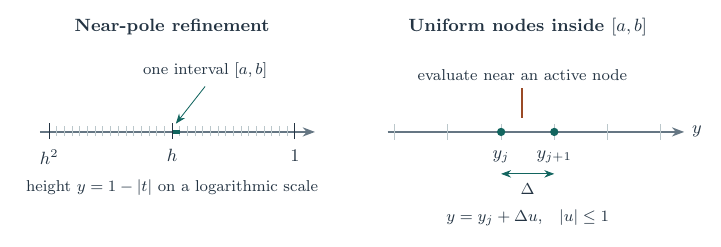}}
\caption{On the left, successive height bands have equal lengths on a logarithmic scale. On the right, one band $[a,b]$ is subdivided at equally spaced nodes $y_j$. The displacement $y-y_j=\Delta u$ determines where to evaluate the Taylor polynomial stored at the active node.}\label{fig:polar-taylor}
\end{figure}

On $0\le y\le h^2$, use the constant $F(h^2)$, with error $\mathcal O(h)$ and zero angular speed. For the remaining heights, take $a_i=h^{2-i/16}$, $0\le i\le32$.
Split each $[a,b]=[a_i,a_{i+1}]$ into $n_{\rm band}=\lceil h^{-1/8}\rceil$
equal parts of length $\Delta=(b-a)/n_{\rm band}$, as in Figure~\ref{fig:polar-taylor}. For sufficiently small $h$, $b/a=h^{-1/16}$, $a\ge h^2$, and $n_{\rm band}\asymp h^{-1/8}$ imply
\begin{equation*}
 \Delta\gtrsim h^{17/8},\qquad \Delta/a\le h^{1/16}.
\end{equation*}
All implicit constants in this proof are universal.

Fix the Taylor degree $m_{\rm Tay}=32$. At each $y_j=a+j\Delta$, $0\le j\le n_{\rm band}$, form
$c_{j0}=F(y_j)$ and $c_{j\ell}=F^{(\ell)}(y_j)\Delta^\ell/\ell!$ for
$1\le \ell\le m_{\rm Tay}$. These coefficients have absolute value at most one when $h$ is sufficiently small: $F$ takes values in $[0,1/2]$ and $|c_{j\ell}|\lesssim \sqrt{y_j}(\Delta/y_j)^\ell$ for $\ell\ge1$. Put $V_j(u)=\sum_{\ell=0}^{m_{\rm Tay}} c_{j\ell}u^\ell$. If $|u|\le1$ and $y=y_j+\Delta u\in[a,b]$, Taylor's formula gives
\begin{equation}\label{eq:angle-remainders}
 \begin{aligned}
 |V_j(u)-F(y)|&\lesssim \sqrt y\,(\Delta/y)^{m_{\rm Tay}+1},\\
 |\Delta^{-1}V_j'(u)-F'(y)|&\lesssim y^{-1/2}(\Delta/y)^{m_{\rm Tay}}.
 \end{aligned}
\end{equation}
Indeed, every intermediate height is comparable to $y$, since $\Delta/y\le h^{1/16}$. Apply the derivative estimate of order $m_{\rm Tay}+1$ to the Taylor remainders of $F$ and $F'$.

\paragraph*{Step 2. Reading the polynomial coefficients.}
For a band $[a,b]$, normalize height by $z=(y-a)/(b-a)$. For $\nu\in\{-1/2,-1/4,0,1/4\}$ write $v=1+n_{\rm band}z+\nu$ and put
\begin{equation*}
 j_{\nu}=v-\tfrac12\tau(2v)-1,\quad
 u_{\nu}=\tfrac12\tau(2v)-\nu,\quad
 m_{\nu}=\tau(2v+1-\tau(2v+1)).
\end{equation*}
If $s$ is the fractional part of $v$, the mask $m_{\nu}$ equals $4s$
for $s\in[0,1/4]$, $2-4s$ for $s\in[1/4,1/2]$ and zero otherwise.
Thus $\sum_{\nu} m_{\nu}(y)=1$ for every $y\in[a,b]$, and for each shift $\nu$
we have $|m_{\nu}'(y)|\le 4/\Delta$ for almost every $y\in[a,b]$.

On each component of $\{m_{\nu}>0\}$, $0<s<1/2$ gives $\tau(2v)=2s$, so $j_\nu=\lfloor v\rfloor-1$ is constant and $u_\nu=s-\nu$. The mask vanishes when $v<1$, and $v\le n_{\rm band}+5/4$, giving $0\le j_\nu\le n_{\rm band}$. Since $j_\nu+u_\nu=n_{\rm band}z$, we have $y=y_{j_\nu}+\Delta u_\nu$ and $u_\nu'=1/\Delta$ there. On the whole band $|u_\nu|\le1$.

Set $\varepsilon=h^5$, $K_{\rm Tay}=\lceil1/\varepsilon\rceil$, $P=n_{\rm band}+1$ and $V=2K_{\rm Tay}$. For each degree $\ell$ and address $j$, store the nearest integer $a_j$ to $K_{\rm Tay}(1+c_{j\ell})$, so $0\le a_j\le V$. Write $[z]_{[a,b]}=\min\{b,\max\{a,z\}\}$. Feed $n_{\rm band}[j_\nu/n_{\rm band}]_{[0,1]}/P$ to the lookup of Section~\ref{sec:digit-lookup}. Its output stays in $[0,1]$ and equals $a_{j_\nu}/V$ on the active set. Doubling it and subtracting one gives $b_{\nu\ell}\in[-1,1]$ with
\begin{equation*}
 |b_{\nu\ell}-c_{j_{\nu}\ell}|\le (2K_{\rm Tay})^{-1}\le\varepsilon
 \qquad\text{on }\{m_{\nu}>0\}.
\end{equation*}
\revise{The readout $b_{\nu\ell}$ is constant on each active component because its address is constant there.}
To check the storage cost, let $\ell_{NT}=\ln(eNT)$. Since $h^{-1}=N^2\ell_{NT}$, a column has $P=\mathcal{O}(h^{-1/8})$ records, each using $g=\mathcal{O}(\ln(e/h))$ bits. A matrix of order $N$ stores groups of $\lceil P/N^2\rceil$ records in its entries as in Section~\ref{sec:digit-lookup}. The number of bits in one entry obeys
\begin{equation*}
 g\lceil P/N^2\rceil
 \lesssim \ln(e/h)+h^{-1/8}\ln(e/h)/N^2
 \lesssim \ell_{NT}+h^{-1/4}/N^2
 \lesssim \ell_{NT}.
\end{equation*}
Here $\ln(e/h)\lesssim \ell_{NT}$ and $h^{-1/4}/N^2=N^{-3/2}\ell_{NT}^{1/4}$. Moreover $P$ and $K_{\rm Tay}$ are bounded by fixed powers of $eNT$. These are the integer lookup hypotheses. Each column can therefore be read at width $\mathcal{O}(N)$, constant depth and parameter bound $T$, including at $T=1$.

\paragraph*{Step 3. Polynomial evaluation and derivative estimates.}
On $|u|\le1$ put
$p(u)=(e^{-\varepsilon}-e^{-\varepsilon(1+u)})/\varepsilon$, and on $0\le m\le1$
put $q(m)=(1-e^{-\varepsilon m})/\varepsilon$. Then $p(0)=q(0)=0$,
$|p(u)|\le |u|$, and $0\le q(m)\le m$. Their derivatives are
$e^{-\varepsilon(1+u)}$ and $e^{-\varepsilon m}$, so
\begin{equation*}
 |p'-1|,|p-u|\le2\varepsilon,\qquad |q'-1|,|q-m|\le\varepsilon .
\end{equation*}
Define the band readout by
\begin{equation*}
 S(y)=\sum_{\nu} q(m_{\nu})\sum_{\ell=0}^{m_{\rm Tay}} p(b_{\nu\ell})p(u_{\nu})^\ell .
\end{equation*}
The expression is exactly realizable. Expanding a summand yields
a finite linear combination of exponentials of sums of nonpositive
affine expressions, \revise{using $e^s=1+\sigma_{0,0}(s/\ln 2)$ for $s\le0$.}
The number of terms depends only on the Taylor degree, and each coefficient is bounded
by $C\varepsilon^{-(m_{\rm Tay}+2)}$. The affine readout is bounded by $m_{\rm Tay}+1$.
If $m_{\nu}=0$, that entire term vanishes even for an unreliable address.

On each active interval $b_{\nu\ell}$ is constant. For the fixed shift $\nu$ put $j=j_{\nu}$ and write $W_{\nu}(u)=\sum_{\ell=0}^{m_{\rm Tay}} p(b_{\nu\ell})p(u)^\ell$. The Taylor coefficients are bounded and the degree is fixed. Since $p$ is $\mathcal{O}(\varepsilon)$ close to the identity in value and derivative, the product rule gives
\begin{equation*}
 |W_{\nu}(u)-V_j(u)|+|W_{\nu}'(u)-V_j'(u)|\lesssim\varepsilon .
\end{equation*}
The same estimates for $q$ show that the difference between $S(y)$
and the ideal blend
$\sum_{\nu:\,m_{\nu}(y)>0} m_{\nu}(y)V_{j_{\nu}(y)}(u_{\nu}(y))$
is $\mathcal{O}(\varepsilon)$ in value and $\mathcal{O}(\varepsilon/\Delta)$
in derivative on the active pieces. Indeed, $|m_{\nu}'|+|u_{\nu}'|\lesssim1/\Delta$ there. Each summand is locally Lipschitz. It vanishes wherever its mask is zero, so its derivative is zero almost everywhere on that set.

When differentiating the ideal blend, $\sum_{\nu} m_{\nu}'=0$. The terms with differentiated masks are therefore $\sum_{m_{\nu}>0}m_{\nu}'(V_{j_{\nu}}(u_{\nu})-F(y))$. Multiplying the first Taylor bound in~\eqref{eq:angle-remainders} by $\mathcal{O}(1/\Delta)$ gives the same order as the second bound. Consequently
\begin{align*}
 |S-F|&\lesssim h^{(m_{\rm Tay}+1)/16}+h^5=o(h),\\
 |S'-F'|&\lesssim y^{-1/2}h^{m_{\rm Tay}/16}+h^{23/8}\qquad\text{a.e.}
\end{align*}
The last term uses $\varepsilon=h^5$ and $\Delta\gtrsim h^{17/8}$.

\paragraph*{Step 4. Gluing the bands.}
Write $S_i$ for the constructions on the 32 bands. On $[0,1]$ put
\begin{equation*}
 \widetilde F(y)=F(h^2)+
 \sum_{i=0}^{31}\bigl(S_i([y]_{[a_i,a_{i+1}]})-F(a_i)\bigr).
\end{equation*}
With $F$ in place of each $S_i$, this sum telescopes to $F(\max(y,h^2))$. \revise{Each of the 32 replacements incurs uniform error $o(h)$ and contributes zero derivative outside its band.} Define
\begin{equation*}
 A_h(t)=\left[\tfrac12+\widetilde F(\min(1,1-t))
                   -\widetilde F(\min(1,1+t))\right]_{[0,1]}.
\end{equation*}
One argument is one and the other is $y=1-|t|$. Since $F(1)=1/2$, the corresponding expression with $F$ in both slots equals $\arccos(t)/\pi$ on both hemispheres. The flattening error is $\mathcal{O}(h)$, so $A_h(\cos\theta)$ approximates $\theta/\pi$ uniformly to order $h$.

Within each band, $|dy/d\theta|=\sqrt{y(2-y)}$ absorbs the factor $y^{-1/2}$ in the derivative error, and the normalized angle $\theta/\pi$ has derivative $1/\pi$. Continuity across band boundaries and the equator, constancy on the caps, and nonexpansive clipping give a global angular Lipschitz bound. An absolute lower width threshold ensures the required smallness of $h$ for all $T\ge1$.

\paragraph*{Step 5. Size and parameter budget.}
For the normalized band coordinate use $((y-a)_+-(y-b)_+)/(b-a)\in[0,1]$, where $z_+=\max\{0,z\}$. The normalized address $j_\nu/n_{\rm band}$ is bounded before clipping. Section~\ref{sec:dta-transfer} implements bounded affine rows and the wave phases of size $\mathcal O(n_{\rm band})$. For Step~3, normalize signed coefficients and displacements on identity channels. The nonpositive exponential arguments have bounded affine coefficients since the degree is fixed, so a fixed number of copies suffices even at $T=1$. All larger coefficients outside the table readers occur in wave phases or affine rows with bounded outputs and grow at most polynomially in $h^{-1}=N^2\ln(eNT)\le(eNT)^3$. The same amplification construction applies. Evaluating the fixed number of bands, shifts and columns in succession on normalized channels gives width $\mathcal O(N)$, absolute depth and parameter bound $T$. At each $N$ one fully connected graph accommodates all $T$.

\par\medskip

\section{Optimality and weaker H\"older norms}\label{sec:optimal}
Section~\ref{sec:packing} proves sharpness by comparing network covers with packings of spherical targets. Sections~\ref{sec:first-width} and~\ref{sec:linear-width} show that the minimum width for the general rate grows linearly with $d$. Section~\ref{sec:weaker} derives rates in weaker H\"older norms and compares fixed architectures on a great circle.

\subsection{Parameter covers and the proof of Proposition~\ref{prop:cover}}\label{sec:packing}
\begin{figure}[htbp]\centering
\ScaleFigure{v7-orbit-packing}{\includegraphics[width=.7806\linewidth]{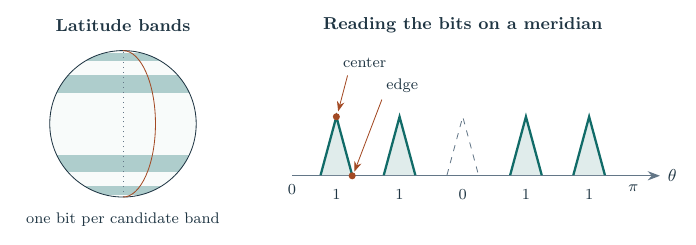}}
\caption{An axial bump occupies an entire latitude band (left). Its meridional profile (right) records the same center-to-edge increment. The schematic shows linear bumps ($\beta=1$) over the full angular range. The \revise{first packing argument} places their centers in $[0,1]$ radians.}\label{fig:v7-orbit-packing}
\end{figure}

A uniform cover of radius $v$ approximates every candidate network within $v$. We construct more targets than the cover has elements by placing independently selectable bumps on a spherical cap or, for axial targets, on latitude bands (Fig.~\ref{fig:v7-orbit-packing}). A center-to-edge increment identifies whether a bump is present.

\begin{proof}
Fix width bound $N$, hidden depth bound $L$, parameter bound $T\ge1$ and an activation bounded by $M$ with Lipschitz constant at most $K$. At each positive depth, embed every admissible graph in the fully connected graph of width $N$ by setting missing connection weights and all outgoing weights of added units to zero. The resulting graph has at most $C_{d,L}N^2$ parameters. The affine case also satisfies this bound. If two parameter vectors on the same graph differ by at most $\delta$ in maximum norm, let $\Delta_j$ be the maximum change in a layer-$j$ coordinate over all sphere inputs. Bounded hidden values and the Lipschitz condition give
$\Delta_j\le C_{d,M,K}N(\delta+T\Delta_{j-1})$, with $\Delta_0=0$.
The affine output satisfies the same bound up to a constant. Its change is therefore at most $C_{d,L,M,K}(eNT)^{L+1}\delta$. Rounding parameters finely enough to keep this quantity below $v$ and taking the union over depths gives a uniform cover $\mathcal C_v$ with
\begin{equation*}
 \ln |\mathcal C_v|\le C_{d,L,M,K} N^2
 \bigl(\ln(eNT)+\ln(1/v)\bigr),\qquad 0<v\le1.
\end{equation*}

Take $k=d$ for general fields and $k=1$ for axial fields. For an integer $q\ge1$, set $s=(4\sqrt{k}\,q)^{-1}$. In the general case, divide $[-1/(2\sqrt d),1/(2\sqrt d)]^d$ into $q^d$ congruent cubes and lift their centers $\bm v$ to $(\bm v,\sqrt{1-\|\bm v\|_2^2})$. The geodesic separation is at least the planar spacing $4s$. In the axial case use the midpoints of $q$ equal subintervals of $[0,1]$ in polar angle, again separated by $4s$. At each center independently include or omit the bump $(s-\rho)_+^\beta$, where $\rho$ is geodesic distance to the center or absolute angular distance to its central latitude. The maximum of zero and the selected bumps is in the unit class: each distance is $1$-Lipschitz and $|a^\beta-b^\beta|\le|a-b|^\beta$ for $a,b\ge0$. For each center, choose a point at distance $s$ from it, along the same meridian in the axial case. Since the centers are at least $4s$ apart, all other bumps vanish at both test points. The resulting center-to-edge increment is $s^\beta$ when the bump is selected and zero otherwise, giving $2^{q^k}$ distinct targets.

If each target admitted increment error below $s^\beta/4$ at scale $r\ge s$, rounding its approximant to $\mathcal C_{s^\beta/16}$ would change each tested increment by at most $s^\beta/8$. Thresholding its magnitude at $s^\beta/2$ would recover every bit. Thus $q^k\ln2\le\ln|\mathcal C_{s^\beta/16}|$. Set $h=[N^2\ln(eNT)]^{-1/k}$ and $z=qh$. For $z\ge1$, the cover bound and $\ln(h^{-k})\le3\ln(eNT)$ give
\begin{equation*}
 \ln|\mathcal C_{s^\beta/16}|\le C_{d,L,M,K,\beta}h^{-k}(1+\ln z),
 \qquad q^k=z^kh^{-k}.
\end{equation*}
The two inequalities contradict each other for $z\ge z_0$ with $z_0$ sufficiently large in terms of $d,L,M,K,\beta$. Given $0<r\le\pi$, take $q=\lceil\max\{z_0/h,(4\sqrt{k}\,r)^{-1}\}\rceil$.
Then $c\min\{h,r\}\le s\le r$, so some target incurs increment error at least $s^\beta/4$ for every admissible network. At $r=\pi$, the inequality $\omega_S(f-\Psi;\pi)\le2\|f-\Psi\|_\infty$ gives the uniform lower bound.

\revise{\emph{Dimension-independent axial bound.}
Let $\sigma\in\mathscr A_{K_0}$, $N\ge1$ and $B=N^2\ln(eNT)$. It suffices to cover the network values at finitely many points. Choose a unit vector $\bm w\perp\bm p$ supported on at most two coordinates, by solving one homogeneous equation in two unknowns. On the meridian
\begin{equation*}
 \bm x(t)=t\bm p+\sqrt{1-t^2}\,\bm w,\qquad 1/4\le t\le1/2,
\end{equation*}
the speed is at most $2$. For an integer $q\ge1$ set $D=16q$, $s=1/D$ and $t_i=1/4+(4i+2)s$, $0\le i<q$. Independently select or omit each bump $(s-|\bm p^\top\bm x-t_i|)_+^\beta$. The maximum $f$ of zero and the selected bumps belongs to $\mathcal Z_{\bm p}^\beta$ since height is $1$-Lipschitz. For $F(t)=f(\bm x(t))$, set
\begin{equation*}
 \Lambda_i F=F(t_i)-\tfrac12\bigl(F(t_i-s)+F(t_i+s)\bigr).
\end{equation*}
Since the centers are $4s$ apart, $\Lambda_iF$ equals $s^\beta$ or $0$ according as the bump is present or absent. The error in this test is at most $\omega_S(f-\Psi;2s)$, by averaging the two center-to-edge increments.}

\revise{Each first-layer form on the meridian is $at+b\sqrt{1-t^2}+c$, where $|b|\le\sqrt2\,T$ and $|c|\le T$. Indeed, $\|\bm w\|_1\le\sqrt2$, whereas the coefficient $a$ along $\bm p$ can grow with $d$. For $0<\delta<1$ put
\begin{equation*}
 R=4\bigl((1+\sqrt2)T+\log_2(1/\delta)\bigr).
\end{equation*}
If $|a|>R$, replace $a$ by $a'$ of the same sign with $R\le|a'|<R+2D$ and $a-a'\in2D\mathbb Z$. At every test height, $t\ge1/4$ ensures that the two arguments have the same sign, and $t\in D^{-1}\mathbb Z$ makes their difference an even integer. On the positive branch the readings coincide. On the negative branch the periodic terms coincide and both exponentials are at most $\delta$.}

\revise{For networks with hidden layers, round the three effective coefficients of each first-layer unit and all subsequent parameters toward zero to multiples of $\delta$. The first hidden values change by at most $(1+3(1+K_0))\delta$. The preceding recurrence now has constants independent of $d$, since all subsequent widths are at most $N$. Thus for $v=s^\beta/16$ and $\delta=v/[C_{L,K_0}(eNT)^{L+1}]$ with a sufficiently large constant, the output error on the test points is at most $v$. For an affine output with no hidden layers, $\Lambda_i$ cancels $at+c$ exactly, so only $b$ needs rounding. The resulting vectors of test values form a $2v$-cover $\mathcal D$ in maximum norm. The centers are vectors in $\mathbb R^q$ and need not come from admissible networks. Counting the mesh points for $O_L(N^2)$ coefficients, all of magnitude at most $R+2D$, gives
\begin{equation*}
 \ln|\mathcal D|\le C_{L,K_0} N^2\ln\bigl((R+2D)/\delta\bigr)
 \le C_{\beta,L,K_0}N^2\bigl(\ln(eNT)+\ln q\bigr).
\end{equation*}
Choose $q=\lceil\max\{AB,1/(8r)\}\rceil$ and set $z=q/B$. Since $\ln B\le3\ln(eNT)$, the last bound is at most $C_{\beta,L,K_0}B(1+\ln z)<q\ln 2$ if $A$ is sufficiently large. Since $2s\le r$, an increment error below $s^\beta/4$ for every target would let us recover all $2^q$ labelings from $\mathcal D$ by thresholding at $s^\beta/2$, since $s^\beta/4+2v<s^\beta/2$. This is impossible. Now $s\asymp\min\{r,B^{-1}\}$, and taking $r=\pi$ again proves the uniform bound.}
\end{proof}

\subsection{Why general fields require a minimum width}\label{sec:first-width}
\revise{Every first layer of width at most $d$ forces a reflection symmetry.} Its input matrix $\bm A$ annihilates a unit vector $\bm v\in\mathbb R^{d+1}$. For the reflection $\bm R_{\bm v}=\bm I-2\bm v\bm v^\top$ we have $\bm A\bm R_{\bm v}=\bm A$, hence the network output is invariant under $\bm R_{\bm v}$. An affine output with no hidden layer has the same property.

For a target without such symmetry, take $\bm a=(1,\ldots,1)^\top$, $\bm D=\operatorname{diag}(1,\ldots,d+1)$ and
\begin{equation*}
 f(\bm x)=c_{\rm norm}(\bm a^\top\bm x+\bm x^\top\bm D\bm x).
\end{equation*}
This polynomial is bounded and Lipschitz on the sphere, so $c_{\rm norm}>0$ can be chosen with $f\in\mathcal H^\beta$. If $f\circ\bm U=f$ for an orthogonal $\bm U$, the odd and even parts separately give $\bm U^\top\bm a=\bm a$ and, by homogeneity, $\bm U^\top\bm D\bm U=\bm D$. The distinct eigenvalues of $\bm D$ force $\bm U$ to preserve each coordinate line. Fixing $\bm a$ fixes every sign, giving $\bm U=\bm I$. By compactness and continuity, $\min_{\bm v\in\mathbb S^d}\|f-f\circ\bm R_{\bm v}\|_\infty>0$. Every network of width $N\le d$ therefore incurs uniform error at least half this minimum. Whether width $d+1$ suffices for the sharp rate remains open.

\subsection{A linear sufficient width for general fields}\label{sec:linear-width}
\revise{For an absolute constant $C_*$, Theorem~\ref{thm:general} holds for every integer $N\ge C_*(d+1)$ with a depth bound depending only on $d$.} Let $W_d$ be the sufficient width for the parallel construction of Section~\ref{sec:derivations}. For $N<W_d$,
\begin{equation*}
 \ln(eT)\le N^2\ln(eNT)\le W_d^2(1+\ln W_d)\ln(eT).
\end{equation*}
It suffices in this range to realize order $\ln(eT)$ cells with width proportional to $d+1$.

\paragraph*{Fixed-size lookup.}
Use the integer formulas of Sections~\ref{sec:integer-addresses}--\ref{sec:sample-storage} with array side $n=2$. For an auxiliary bound $T_{\rm code}\ge1$, choose the largest dyadic $H$ with $H^d\le4\ln(2eT_{\rm code})$. Then $H^d\asymp_d\ln(2eT_{\rm code})$. We arrange $H\ge4$ below. If $H^\beta<4$, the zero output has error at most $4H^{-\beta}$. Otherwise each sample list has length $P\le H^d/b$, uses $g\le Cb$ bits per digit and stores $m=\lceil P/4\rceil$ digits per group, where $b$ is the run length. Thus $A=gm\le C(b+H^d)\le C'\ln(2eT_{\rm code})$. The four stored coefficients $\ell_{ij}$ lie in $[0,1]$. The normalized address divisions and digit extraction of Section~\ref{sec:digit-lookup} apply with $n=2$, and both phase factors $2^{A+1}$ and $2^g$ are polynomially bounded in $2eT_{\rm code}$.

\paragraph*{Width and depth.}
Process one chart and translated grid at a time. Retain the $d+1$ inputs, $d$ translated coordinates and $d$ mask values. \revise{Use $d$ temporary channels to compute $w_i=\tau(2Hz_i)$ for the translated coordinates $z_i$. By Section~\ref{sec:integer-addresses}, applying $\sigma_{0,0}$ to $H^{-d}\sum_{i=1}^d H^{i-1}(Hz_i-w_i/2)$ gives the normalized cell address on each reliable half-cell.} The divisions, $2$-by-$2$ array selection and three lookups require only a fixed number of additional channels. Evaluate the subset expansion of $P_{1/H,d+1}$ in Section~\ref{sec:masks} sequentially. Each exponential is in $[0,1]$, so each partial sum has magnitude at most $2^{d+1}$ and can be normalized before restoring the final factor $2^{d+1}H^{d+1}$. Completed shifts contribute at most their partition functions, keeping their cumulative sum in $[0,1]$. Reuse the same channels across the $4^d$ shifts and retain only the running maximum of the $2(d+1)$ chart scores, which lie in $[-4,1]$. This uses at most $c_0(d+1)$ channels for an absolute $c_0$. The number of chart, shift and subset steps depends only on $d$, and each digit lookup has fixed depth regardless of list length.

\paragraph*{Parameter bound.}
For $|z|\le M$ with $M\ge1$, carry $(1+z/M)/2$ on the identity interval of the pure DTA. Affine rows undo these normalizations to compute each new phase or stored value. The absolute value, minimum and clipping formulas are those of Section~\ref{sec:caps}. The address gains, digit-extraction phases and product factor $2^{d+1}H^{d+1}$ are bounded by powers of $2eT_{\rm code}$ with exponents depending only on $d$. The chart coefficients depend only on $d$, and $K_{\rm samp}\le H$ uniformly in $\beta$. Hence all parameters are bounded by $C_d(2eT_{\rm code})^{D_d}$ for some $D_d\ge1$. Choosing $T_{\rm code}=T^{1/(2D_d)}$ makes this bound at most $T$ and gives $H\ge4$ whenever $T\ge T_d$ for a dimension-dependent $T_d$. In this range, $H^d\asymp_d\ln(eT)\asymp_d N^2\ln(eNT)$. The sequential evaluation gives the same chart output as Sections~\ref{sec:masks} and~\ref{sec:caps}, with error at most $C_{d,\beta}H^{-\beta}$ and geodesic seminorm at most $C_d$.

Proposition~\ref{prop:family-overhead} preserves the parameter bound and gives width at most $C_{\mathrm{sim}}((d+1)+c_0(d+1))$. Thus $C_*\ge C_{\mathrm{sim}}(1+c_0)$ suffices. For each intermediate width, fix the graph with all evaluation stages and disable unused lookups by constant parameters. For $T<T_d$ the zero output has error at most one. Since $N^2\ln(eNT)\le W_d^2\ln(eW_dT_d)$ in this width range, enlarging $C_{d,\beta}$ to at least $[W_d^2\ln(eW_dT_d)]^{\beta/d}$ gives the stated bound. Taking the larger depth of the parallel and sequential constructions completes the proof.

\subsection{Errors in weaker H\"older norms}\label{sec:weaker}
Fix $0<\alpha<\beta\le1$. For $f$ in the general or axial unit class, take the output $\Phi$ of Theorem~\ref{thm:general} or~\ref{thm:axial} at admissible width $N$ and parameter bound $T\ge1$. Put $h=[N^2\ln(eNT)]^{-1/k}$ with $k=d$ or $1$, respectively. Corollary~\ref{cor:sharp-increments} bounds the $\alpha$-H\"older quotient at distance $r$ by $C_{d,\beta}r^{-\alpha}\min\{r,h\}^\beta$, maximized at $r=h$. Together with the uniform estimate this gives
\begin{equation*}
 \|f-\Phi\|_\infty+[f-\Phi]_{\alpha,S}\le C_{d,\beta}h^{\beta-\alpha}.
\end{equation*}
The same $\Phi$ works for every $\alpha<\beta$. Conversely, $[f-\Psi]_{\alpha,S}\ge h^{-\alpha}\omega_S(f-\Psi;h)$ for every candidate $\Psi$. The increment lower bound of Corollary~\ref{cor:sharp-increments} at $r=h$ therefore gives the matching order.

For an explicit comparison with fixed polynomial degree and fixed ReLU architectures, take $\bm p\in\mathbb S^d$ and
\begin{equation*}
 f_m(\bm x)=\frac{\cos(m\,d_S(\bm p,\bm x))}{2m^\beta},
 \qquad m=1,2,\ldots .
\end{equation*}
The numerator changes by at most $\min\{2,m\,d_S(\bm x,\bm y)\}$, so $f_m\in\mathcal H^\beta$. Parametrize a great circle by $\bm x(t)=\bm p\cos t+\bm w\sin t$, where $\bm w$ is a unit vector orthogonal to $\bm p$ and $0\le t\le2\pi$. Since $d_S(\bm p,\bm x(t))=\min\{t,2\pi-t\}$ and $m$ is an integer, $f_m(\bm x(t))=\cos(mt)/(2m^\beta)$. Error below $(2m^\beta)^{-1}$ forces alternating signs at all $2m$ extrema. A spherical polynomial of degree $n<m$ restricts to a trigonometric polynomial with at most $2n$ zeros unless it vanishes identically. Thus the zero polynomial attains the best error $(2m^\beta)^{-1}$.

For a fixed Cartesian-input ReLU graph, on each arc with a fixed preceding activation pattern every next preactivation has the form $a\cos t+b\sin t+c$. It either vanishes identically or introduces at most two zeros per arc. Induction bounds the number of arcs in terms of the graph alone. The output has the same trigonometric form on each final arc, so its number of strict sign alternations is uniformly bounded. For sufficiently large $m$ the best error is again $(2m^\beta)^{-1}$. The fixed graph of Theorem~\ref{thm:general} approximates every such target arbitrarily well as $T$ increases.

\section{Approximate symmetry, sampling, and finite network examples}\label{sec:latitude-example}
Section~\ref{subsec:approx-axis} quantifies the error due to imperfect symmetry, and Section~\ref{sec:axial-residual} bounds the best uniform error attainable with a prescribed residual class. Section~\ref{sec:zonal-sampling} compares equal-angle and equal-height sampling, and Section~\ref{sec:zonal-spline-experiment} realizes a height-linear interpolant on an equal-angle grid with one hidden layer.
\subsection{Fields with an approximate axis of symmetry}
\label{subsec:approx-axis}
Fix a pole $\bm p\in\mathbb S^d$, $0<\beta\le1$, and $f\in\mathcal H^\beta$. Let $M_{\bm p}(a)$ and $m_{\bm p}(a)$ be the maximum and minimum of $f$ on the compact latitude of polar angle $a$. Define the symmetry defect and midpoint profile by
\begin{equation*}
 D_{\bm p}(f)=\tfrac12\sup_{0\le a\le\pi}\bigl(M_{\bm p}(a)-m_{\bm p}(a)\bigr),
 \qquad
 g_{\bm p}(a)=\tfrac12\bigl(M_{\bm p}(a)+m_{\bm p}(a)\bigr).
\end{equation*}

\begin{proposition}[Uniform error under a symmetry constraint]\phantomsection\label{prop:approx-axis}
Let $d\ge1$ be an integer, $0<\beta\le1$, $\bm p\in\mathbb S^d$, and $f\in\mathcal H^\beta$. The uniform distance from $f$ to the continuous functions constant on each latitude about $\bm p$ equals $D_{\bm p}(f)$. The midpoint field $g_{\bm p}\circ\theta_{\bm p}$ belongs to $\mathcal Z_{\bm p}^\beta$ and attains this distance. Moreover,
\begin{equation*}
 2D_{\bm p}(f)=\sup_{\bm U\in\mathrm G_{\bm p}}\|f\circ\bm U-f\|_\infty ,
\end{equation*}
where $\mathrm G_{\bm p}$ is the group of orthogonal transformations fixing $\bm p$.

Fix $K_0>0$, an integer $N\ge N_{\rm ax}$ and $T\ge1$, with $N_{\rm ax},L_{\rm ax}$ as in Theorem~\ref{thm:axial}. On a graph with $d+1$ Cartesian inputs, hidden width at most $N$ and hidden depth at most $L_{\rm ax}$, one choice of parameters in $[-T,T]$ gives the same invariant scalar output $\Phi_{\bm p}$ for every $\sigma\in\mathscr A_{K_0}$, with
\begin{equation*}
 D_{\bm p}(f)\le\|f-\Phi_{\bm p}\|_\infty
 \le D_{\bm p}(f)+C_\beta\bigl[N^2\ln(eNT)\bigr]^{-\beta},
\end{equation*}
where $C_\beta$ depends only on $\beta$. The lower bound holds for every exactly invariant network output.
\end{proposition}
\begin{proof}
Along a fixed meridian the points at polar angles $a,b$ are $|a-b|$ apart. Taking maxima over meridians in the H\"older bound gives $|M_{\bm p}(a)-M_{\bm p}(b)|\le |a-b|^\beta$, and the same holds for the minima. Their midpoint therefore defines a field in $\mathcal Z_{\bm p}^\beta$ by Lemma~\ref{lem:zonal-quotient}. For a constant prediction $c$ on one latitude,
\begin{equation*}
 \max_{\theta_{\bm p}(\bm x)=a}|f(\bm x)-c|
 =\tfrac12\bigl(M_{\bm p}(a)-m_{\bm p}(a)\bigr)+|g_{\bm p}(a)-c|.
\end{equation*}
Minimizing over $c$ and maximizing over $a$ gives $D_{\bm p}(f)$. Transitivity of $\mathrm G_{\bm p}$ on each latitude gives the group formula. Theorem~\ref{thm:axial} applied to the midpoint field gives the network estimate by the triangle inequality.
\end{proof}

\revise{Choose a two-dimensional subspace containing $\bm p$ and $\bm p'$. The rotation through $a=d_S(\bm p,\bm p')$ in this plane that takes $\bm p$ to $\bm p'$ acts as the identity on its orthogonal complement. It maps corresponding latitudes to each other and moves each point by at most $a$.} Thus both extrema change by at most $a^\beta$, giving $|D_{\bm p}(f)-D_{\bm p'}(f)|\le a^\beta$. Compactness gives a minimizing axis. Since $D_{-\bm p}(f)=D_{\bm p}(f)$, a network about an estimated axis $\widehat{\bm p}$ \revise{at axis distance $a_*=\arccos|\bm p^\top\widehat{\bm p}|\in[0,\pi/2]$} achieves uniform error at most
\begin{equation*}
 D_{\bm p}(f)+a_*^\beta+C_\beta\bigl[N^2\ln(eNT)\bigr]^{-\beta}.
\end{equation*}

\subsubsection*{A sharp transition for nearly axial classes}
Fix the pole $\bm p$. For $0\le\eta\le1$ let
\begin{equation*}
 \mathcal H^\beta_{\bm p,\eta}
   =\{f\in\mathcal H^\beta:D_{\bm p}(f)\le\eta\}.
\end{equation*}

\begin{corollary}[Worst-case error under a bound on the symmetry defect]\phantomsection\label{cor:axial-defect}
Fix an integer $d\ge1$, an exponent $0<\beta\le1$, a pole $\bm p\in\mathbb S^d$, and an activation $\sigma\in\mathscr A_{K_0}$ with $K_0>0$. Let $L\ge\max\{L_d,L_{\rm ax}\}$ and $N\ge\max\{N_d,N_{\rm ax}\}$ be integers, with thresholds as in Theorems~\ref{thm:general} and~\ref{thm:axial}, and let $T\ge1$. For $0\le\eta\le1$, write
\begin{equation*}
 E_\eta=\sup_{f\in\mathcal H^\beta_{\bm p,\eta}}\,
 \inf_{\Psi\in\mathcal N_\sigma(N,L,T)}\|f-\Psi\|_\infty ,
\end{equation*}
where $\Psi$ ranges over scalar network outputs with all $d+1$ Cartesian inputs, hidden width at most $N$, at most $L$ hidden layers, and every parameter in $[-T,T]$. Then
\begin{equation}\label{eq:axial-defect-rate}
 \revise{E_\eta\asymp
 \max\!\left\{\bigl[N^2\ln(eNT)\bigr]^{-\beta},\;
   \min\!\left\{\eta,\bigl[N^2\ln(eNT)\bigr]^{-\beta/d}\right\}\right\}.}
\end{equation}
The comparison constants depend only on $d,\beta,L,K_0$.
\end{corollary}
\begin{proof}
Write $h=[N^2\ln(eNT)]^{-1/d}$ for the general spherical resolution, so $0<h\le1$. Theorem~\ref{thm:general} and Proposition~\ref{prop:approx-axis} give upper bounds $C_{d,\beta}h^\beta$ and $\eta+C_\beta h^{d\beta}$, respectively. Since $h^{d\beta}\le h^\beta$, their minimum is bounded by a constant times the right-hand side of~\eqref{eq:axial-defect-rate}.

The inclusion $\mathcal Z_{\bm p}^\beta\subseteq\mathcal H^\beta_{\bm p,\eta}$ gives $E_\eta\ge c h^{d\beta}$ by Theorem~\ref{thm:uniform-lower}. For $\eta>0$, use the general-field packing from Proposition~\ref{prop:cover} with its fixed constant $z_0$, $r=\eta^{1/\beta}$, and
\begin{equation*}
 q=\left\lceil\max\!\left\{z_0/h,\,(4\sqrt d\,r)^{-1}\right\}\right\rceil,
 \qquad s=(4\sqrt d\,q)^{-1}.
\end{equation*}
Its $2^{q^d}$ targets take values in $[0,s^\beta]$, so each has defect at most $s^\beta/2\le\eta$. They are pairwise $s^\beta$ apart in uniform norm. The network cover at tolerance $s^\beta/16$ has fewer than $2^{q^d}$ elements. If every target admitted error below $s^\beta/4$, two targets would lie within $5s^\beta/16$ of the same cover element, contradicting their separation. Since $s\ge c\min\{r,h\}$, this gives $E_\eta\ge c'\min\{\eta,h^\beta\}$.
\end{proof}

\begin{figure}[htbp]\centering
\ScaleFigure{near-axial-transition}{\includegraphics[width=.67182\linewidth]{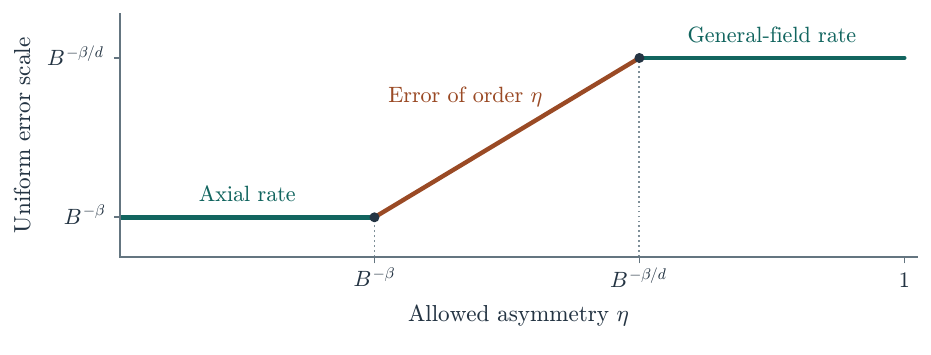}}
\caption{Worst-case error for $D_{\bm p}(f)\le\eta$ \revise{with unrestricted outputs}. On logarithmic axes the curve shows the rate in~\eqref{eq:axial-defect-rate} for $d=2$, $\beta=1$, and $B=2^{16}$, omitting multiplicative constants.}\label{fig:near-axial-transition}
\end{figure}

\revise{For $d\ge2$, Fig.~\ref{fig:near-axial-transition} shows how the worst-case error changes with the allowed defect. It stays at the axial rate until $\eta$ reaches $B^{-\beta}$, then grows proportionally to $\eta$ until it reaches the general rate $B^{-\beta/d}$, where $B=N^2\ln(eNT)$.} For $d=1$ the two rates coincide.

\revise{\emph{Requiring an axial output.}
Let $E_\eta^{\rm ax}$ be defined as in Corollary~\ref{cor:axial-defect} with $\Psi$ restricted to outputs constant on each latitude about $\bm p$. Write $\bar\eta=\min\{\eta,\pi^\beta/2\}$. For $N\ge N_{\rm ax}$ and $L\ge L_{\rm ax}$ we have
\begin{equation*}
 \max\{\bar\eta,c_{\beta,L,K_0} B^{-\beta}\}\le E_\eta^{\rm ax}
 \le \bar\eta+C_\beta B^{-\beta}.
\end{equation*}
Indeed, $D_{\bm p}(f)\le\bar\eta$ throughout the class by the diameter bound. Equality holds for $f(\bm x)=\bar\eta(2d_S(\bm x,\bm w)/\pi-1)$ with a unit $\bm w\perp\bm p$. The two points $\pm\bm w$ lie on the equator and attain the extremes, and $2\bar\eta r/\pi\le r^\beta$ for $0\le r\le\pi$. Proposition~\ref{prop:approx-axis} gives the upper bound and the lower bound $\bar\eta$. The inclusion $\mathcal Z_{\bm p}^\beta\subseteq\mathcal H^\beta_{\bm p,\eta}$ gives the other lower bound by Theorem~\ref{thm:uniform-lower}. Thus at fixed $\eta$ the error tends to $\bar\eta$ as $B\to\infty$.}

\subsection{An axial approximation with a separate residual model}
\label{sec:axial-residual}
\revise{The latitude midpoint gives a canonical decomposition for a prescribed axis. Write}
\begin{equation}\label{eq:midpoint-decomposition}
 z_{\bm p}=g_{\bm p}\circ\theta_{\bm p},\qquad
 \rho_{\bm p}=f-z_{\bm p},\qquad
 \|\rho_{\bm p}\|_\infty=D_{\bm p}(f).
\end{equation}
On each latitude the maximum and minimum of $\rho_{\bm p}$ are opposites. Also
$[\rho_{\bm p}]_{\beta,S}\le 2$, since both $f$ and $z_{\bm p}$ have seminorm at most one.

Let $\mathcal V$ be a class of bounded residual models on $\mathbb S^d$ containing zero. For an integer $N\ge N_{\rm ax}$ and $T\ge1$, let $\Phi_{\bm p}$ approximate $z_{\bm p}$ as in Theorem~\ref{thm:axial}, with width at most $N$, depth at most $L_{\rm ax}$ and parameters in $[-T,T]$. The triangle inequality in~\eqref{eq:midpoint-decomposition} gives
\begin{equation}\label{eq:axial-residual}
 \inf_{v\in\mathcal V}\|f-(\Phi_{\bm p}+v)\|_\infty
 \le C_\beta\bigl[N^2\ln(eNT)\bigr]^{-\beta}
       +\inf_{v\in\mathcal V}\|\rho_{\bm p}-v\|_\infty .
\end{equation}
\revise{Taking $v=0$ gives residual error $D_{\bm p}(f)$. A class $\mathcal V$ adapted to the directional variation can lower this term at its own computational cost.} Given observations $y_i$ at $\bm x_i$, one may fit $v$ to $y_i-\widehat z(\bm x_i)$ after fitting an axial predictor $\widehat z$. A guarantee for such a fit requires assumptions on the observations and fitting rule beyond~\eqref{eq:axial-residual}.

\subsubsection*{A correction recoverable from two measurements}
On $\mathbb S^2$ take $\bm p=(0,0,1)$ and
\begin{equation*}
 f(\bm x)=\tfrac12 x_3+\gamma\psi(\bm x),\qquad
 \psi(\bm x)=x_1^2-x_2^2,\qquad |\gamma|\le\tfrac14 .
\end{equation*}
The field belongs to $\mathcal H^1$ since $|f|\le3/4$ and its Euclidean gradient on the unit ball has norm at most $\sqrt{4\gamma^2+1/4}\le1$. In polar coordinates $\psi=\sin^2\theta\cos(2\varphi)$, so $z_{\bm p}=x_3/2$, $D_{\bm p}(f)=|\gamma|$, and $\mathcal V=\{c\psi:c\in\mathbb R\}$ represents the residual exactly.

\begin{figure}[htbp]\centering
\ScaleFigure{axial-residual}{\includegraphics[width=.907\linewidth]{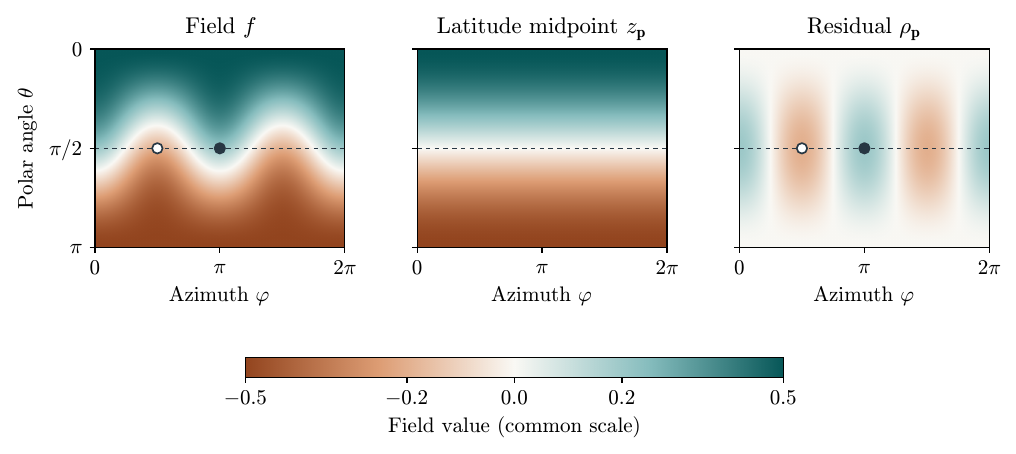}}
\caption{From left to right, $f$, its latitude midpoint $z_{\bm p}$, and its residual $\rho_{\bm p}$ at $\gamma=1/5$, on a common color scale. The marked equatorial points have opposite residuals $\pm1/5$.}\label{fig:axial-residual}
\end{figure}

At the equatorial points $\bm x_+=(-1,0,0)$ and $\bm x_-=(0,1,0)$ in Fig.~\ref{fig:axial-residual}, the axial values agree and $\psi(\bm x_\pm)=\pm1$. If the observations $y_\pm$ have errors at most $\varepsilon_{\rm obs}$, then $\widehat\gamma=(y_+-y_-)/2$ recovers the coefficient to within $\varepsilon_{\rm obs}$. Since $\|\psi\|_\infty=1$, any fitted axial predictor satisfies
\begin{equation*}
 \|f-(\widehat z+\widehat\gamma\psi)\|_\infty
 \le \|z_{\bm p}-\widehat z\|_\infty+\varepsilon_{\rm obs}.
\end{equation*}

\subsection{What latitude samples resolve near a pole}
\label{sec:zonal-sampling}
For a field axial about a known pole, one noiseless measurement determines its value on an entire latitude. Let $0=\theta_0<\cdots<\theta_n=\pi$ be the sampled angles, $\Theta=\{\theta_0,\ldots,\theta_n\}$, and
\begin{equation*}
 h_{\Theta}=\max_{\theta\in[0,\pi]}\min_j|\theta-\theta_j|
          =\tfrac12\max_{0\leq j<n}(\theta_{j+1}-\theta_j).
\end{equation*}
For a profile $g$ with $\|g\|_\infty\le1$ and H\"older constant at most one, the optimal worst-case uniform recovery error is $\min\{1,h_\Theta^\beta\}$. Given the samples $y_j=g(\theta_j)$, consider the envelopes
\begin{equation*}
 g_{\rm lo}(\theta)=\max\{-1,\max_j(y_j-|\theta-\theta_j|^\beta)\},\qquad
 g_{\rm hi}(\theta)=\min\{1,\min_j(y_j+|\theta-\theta_j|^\beta)\}.
\end{equation*}
Every admissible profile lies between them. \revise{For a given $\theta$, choose a nearest sample $\theta_j$. The constraints from that sample and the bounds $[-1,1]$ give $g_{\rm hi}(\theta)-g_{\rm lo}(\theta)\le2\min\{1,|\theta-\theta_j|^\beta\}$.} The midpoint of the envelopes therefore attains the upper bound. Conversely, $g_\pm(\theta)=\pm\min\{1,\operatorname{dist}(\theta,\Theta)^\beta\}$ are admissible because distance to $\Theta$ is $1$-Lipschitz. They have identical samples and differ by $2\min\{1,h_\Theta^\beta\}$ at the center of the widest gap. Lemma~\ref{lem:zonal-quotient} transfers these bounds to the sphere.

Equally spaced angles give $h_{\rm angle}=\pi/(2n)$. Equally spaced heights give $\theta_j=\arccos(1-2j/n)$. Since $|(\arccos)'(t)|$ increases with $|t|$, the largest angular gap lies at a pole and $h_{\rm height}=\tfrac12\arccos(1-2/n)=\arcsin(n^{-1/2})$.
Thus the recovery errors have orders $n^{-\beta}$ for equal angles and $n^{-\beta/2}$ for equal heights (Table~\ref{tab:zonal-sampling}). For the latter grid, the lower bound already follows from profiles supported on a single unsampled polar gap, using distance to its complement in place of distance to $\Theta$.

\begin{table}[H]
\centering
\caption{Optimal worst-case uniform error from $n+1$ noiseless latitude
samples. Each entry is the exact recovery radius above rounded to five
decimal places.}
\label{tab:zonal-sampling}
\begin{tabular}{rcccc}
\hline
&\multicolumn{2}{c}{$\beta=1$}&\multicolumn{2}{c}{$\beta=1/2$}\\
$n$&equal angles&equal heights&equal angles&equal heights\\
\hline
8   &0.19635&0.36137&0.44311&0.60114\\
32  &0.04909&0.17771&0.22156&0.42156\\
128 &0.01227&0.08850&0.11078&0.29750\\
512 &0.00307&0.04421&0.05539&0.21026\\
\hline
\end{tabular}
\end{table}

\subsection{A zonal DTA network with shared parameters}
\label{sec:zonal-spline-experiment}
A single hidden layer can implement interpolation between observations. The following construction interpolates linearly in height at knots equally spaced in angle.
\begin{proposition}[A one-hidden-layer certificate from angular samples]\phantomsection
\label{prop:zonal-finite}
Let $d,m\ge1$ be integers, $\bm p\in\mathbb S^d$, and $0<\beta\le1$. Let $g:[0,\pi]\to\mathbb R$ satisfy $\|g\|_\infty\le1$ and $|g(a)-g(b)|\le|a-b|^\beta$ for all $a,b\in[0,\pi]$, and set $f(\bm x)=g(\arccos(\bm p^\top\bm x))$. From the samples $g(j\pi/m)$, $0\le j\le m$, form the continuous piecewise linear interpolant in the height variable $t=\bm p^\top\bm x$ at knots $t=\cos(j\pi/m)$. Denote its value at $\bm x$ by $I_m f(\bm x)$.

This scalar output is exactly invariant about $\bm p$ and is realized by a network with $d+1$ Cartesian inputs and one hidden layer. The unperturbed activation $\sigma_{0,0}$ requires at most $m$ hidden units. For any $K_0>0$, one choice of parameters in a layer of width $2m$ and its affine readout gives the same interpolant for every $\sigma\in\mathscr A_{K_0}$. In both realizations, the vector $\bm\vartheta$ of all network parameters and the interpolation errors satisfy
\begin{equation*}
 \begin{gathered}
  \revise{\|\bm\vartheta\|_\infty \le C_\beta m^{2-\beta}},
  \qquad \|I_m f-f\|_\infty \le C_\beta m^{-\beta},\\
  \omega_S(f-I_m f;r)\le C_\beta\min\{r,m^{-1}\}^\beta
  \qquad (0<r\le\pi),
 \end{gathered}
\end{equation*}
where $C_\beta$ depends only on $\beta$ and $\omega_S$ measures the largest increment over geodesic distances at most $r$. Thus width $N\ge2m$ and parameter bound \revise{$T\ge\max\{1,C_\beta m^{2-\beta}\}$} suffice for the common realization.
\end{proposition}
\begin{proof}
Set $\Delta=\pi/m$, $t_j=-\cos(j\Delta)$, and $y_j=g(\pi-j\Delta)$ for $0\le j\le m$. Let $S(t)$ linearly interpolate these values. Each interpolated value is a convex combination of samples within angular distance $\Delta$, so $|S(\cos\theta)-g(\theta)|\le\Delta^\beta$.
Let $s_j=(y_{j+1}-y_j)/(t_{j+1}-t_j)$, $0\le j<m$.
The smallest height spacing occurs at the poles. It is $2\sin^2(\pi/(2m))\asymp m^{-2}$, whereas $|y_{j+1}-y_j|\le\Delta^\beta$. Hence $\max_j|s_j|\le C_\beta m^{2-\beta}$. Set
$s_{\rm av}=(s_0+s_{m-1})/2$ and $c_j=(s_j-s_{j-1})/2$ for $1\le j<m$.
The continuous spline with initial value $y_0$ and successive slopes
$s_j$ is
\begin{equation*}
 S(t)=y_0+s_{\rm av}(1+t)+
       \sum_{j=1}^{m-1}c_j\bigl(|t-t_j|-(1+t_j)\bigr).
\end{equation*}
Its first slope is $s_{\rm av}-\sum_j c_j=s_0$, with slope jump $2c_j$ at $t_j$. \revise{For $t=\bm p^\top\bm x$, take the preactivations $q_0=(1+t)/2$ and $q_j=2+(t-t_j)/2$ for $1\le j<m$. Since $q_0\in[0,1]$ and $|t-t_j|\le2$, the unperturbed DTA returns $\tau(q_0)=q_0$ and $\tau(q_j)=|t-t_j|/2$. The output weights of these $m$ units are $2s_{\rm av}$ and $2c_j$, respectively. The affine readout has bias $b=y_0-\sum_{j=1}^{m-1}c_j(1+t_j)$. To evaluate this sum, use $s_j(t_{j+1}-t_j)=y_{j+1}-y_j$ and $t_0=-1$, $t_m=1$. Summation by parts gives}
\begin{equation*}
 \revise{\sum_{j=1}^{m-1}c_j(1+t_j)
    =s_{m-1}-\tfrac12\sum_{j=0}^{m-1}s_j(t_{j+1}-t_j)
    =s_{m-1}-\tfrac12(y_m-y_0).}
\end{equation*}
\revise{Thus $b=(y_0+y_m)/2-s_{m-1}$. For a common realization, replace each $\tau(q)$ by $(1+\sigma(q)-\sigma(q+1))/2$. This uses $2m$ hidden units and changes the bias to $b+s_{\rm av}+\sum_{j=1}^{m-1}c_j=(y_0+y_m)/2$. In both realizations the input weights and biases are bounded by an absolute constant, and every output weight and bias is bounded by $C_\beta m^{2-\beta}$.}

On each angular interval, the height spacing is the integral of $\sin\theta$ over that interval. By concavity, this integral is at least $\Delta/2$ times the maximum of $\sin\theta$ there. Hence $|(S\circ\cos)'(\theta)|=|s_j|\sin\theta\le2\Delta^{\beta-1}$. \revise{Continuity at the knots lets us integrate this bound across successive intervals.} For geodesic distances $r\le\Delta$, the polar angle changes by at most $r$, so the error increment is at most $r^\beta+2\Delta^{\beta-1}r\le3r^\beta$. For $r\ge\Delta$ use twice the uniform error. \revise{Finally, $\min\{r,\Delta\}^\beta\le\pi^\beta\min\{r,m^{-1}\}^\beta$.}
\end{proof}

\Needspace{7\baselineskip}
\section{Conclusions}\label{sec:conclusions}
\revise{Write $B=N^2\ln(eNT)$. At admissible widths and a fixed depth sufficient for the corresponding construction, the optimal worst-case uniform error is of order $B^{-\beta/d}$ for general fields and $B^{-\beta}$ for axial fields throughout the activation family. The axial rate has dimension-independent constants even against unrestricted competitors.} For approximate symmetry, the latitude midpoints provide a best axial profile in the uniform norm. \revise{With defect at most $\eta$, requiring axial outputs gives error of order $\max\{\eta,B^{-\beta}\}$. When both constructions are available, the optimal order for unrestricted outputs is the minimum of this quantity and $B^{-\beta/d}$. For general fields, the obstruction at width $d$ and the linear sufficient width leave open whether width $d+1$ suffices.}

\section*{Acknowledgements}
This work was supported by the National Key Research and Development Program of China (No. 2025YFE0213502), the National Natural Science Foundation of China (No. 12571102),
and the Guangdong Provincial Key Laboratory of Applied Mathematics and Artificial Intelligence (Grant No. 2026B1212020015).

\bibliographystyle{ws-aa}
\bibliography{references}

\begin{thebibliography}{10}

\bibitem{AnWu2024}
C.~An and H.-N. Wu, Is hyperinterpolation efficient in the approximation of
  singular and oscillatory functions?, {\em J. Approx. Theory} {\bf 299}
  (2024) p. 106013, \url{https://doi.org/10.1016/j.jat.2023.106013}.

\bibitem{AtkinsonHan2012}
K.~Atkinson and W.~Han, {\em Spherical Harmonics and Approximations on the Unit
  Sphere: An Introduction}, volume 2044 of {\em Lecture Notes in Mathematics}
  (Springer-Verlag, Berlin, Heidelberg, 2012).

\bibitem{AvelinJulin2025}
B.~Avelin and V.~Julin, Approximation of {BV} functions by neural networks: A
  regularity theory approach, {\em Anal. Appl.} {\bf 23}(7)  (2025)
  1129--1179, \url{https://doi.org/10.1142/S0219530525500046}.

\bibitem{bailleul2022}
A.~Bailleul, Explicit {K}ronecker--{W}eyl theorems and applications to prime
  number races, {\em Res. Number Theory} {\bf 8}(3)  (2022) p.~43,
  \url{https://doi.org/10.1007/s40993-022-00349-2}.

\bibitem{bolcskeiGrohsKutyniokPetersen2019}
H.~B{\"o}lcskei, P.~Grohs, G.~Kutyniok and P.~Petersen, Optimal approximation
  with sparsely connected deep neural networks, {\em SIAM J. Math. Data Sci.}
  {\bf 1}(1)  (2019)  8--45, \url{https://doi.org/10.1137/18M118709X}.

\bibitem{bonev2023spherical}
B.~Bonev, T.~Kurth, C.~Hundt, J.~Pathak, M.~Baust, K.~Kashinath and
  A.~Anandkumar, {Spherical Fourier Neural Operators: Learning Stable Dynamics
  on the Sphere}, in {\em Proc. 40th Int. Conf. Machine Learning (ICML
  2023)\/},   {\bf 202}, (Honolulu, Hawaii, USA, 2023), pp. 2806--2823,
  \url{https://proceedings.mlr.press/v202/bonev23a.html}.

\bibitem{Braun-Griebel2009}
J.~Braun and M.~Griebel, On a {C}onstructive {P}roof of {Kolmogorov}'s
  {S}uperposition {T}heorem, {\em Constr. Approx.} {\bf 30}(3)  (2009)
  653--675, \url{https://doi.org/10.1007/s00365-009-9054-2}.

\bibitem{Bronstein2021Geometric}
M.~M. Bronstein, J.~Bruna, T.~Cohen and P.~Veli{\v{c}}kovi{\'c}, Geometric deep
  learning: Grids, groups, graphs, geodesics, and gauges arXiv:2104.13478,
  (2021).

\bibitem{2013Approximation}
F.~Dai and Y.~Xu, {\em Approximation Theory and Harmonic Analysis on Spheres
  and Balls} (Springer, 2013).

\bibitem{Daubechies-DeVore-Foucart-Hanin-Petrova2022}
I.~Daubechies, R.~DeVore, S.~Foucart, B.~Hanin and G.~Petrova, Nonlinear
  approximation and (deep) {ReLU} networks, {\em Constr. Approx.} {\bf 55}(1)
  (2022)  127--172, \url{https://doi.org/10.1007/s00365-021-09548-z}.

\bibitem{DeVore-Hanin-Petrova2021}
R.~DeVore, B.~Hanin and G.~Petrova, Neural network approximation, {\em Acta
  Numer.} {\bf 30}  (2021)  327--444,
  \url{https://doi.org/10.1017/S0962492921000052}.

\bibitem{lorentz2015constructive}
R.~A. DeVore and G.~G. Lorentz, {\em Constructive Approximation}, volume 303 of
  {\em Grundlehren der mathematischen Wissenschaften} (Springer-Verlag, Berlin,
  1993).

\bibitem{Perekrestenko}
D.~Elbr\"{a}chter, D.~Perekrestenko, P.~Grohs and H.~B\"{o}lcskei, Deep neural
  network approximation theory, {\em IEEE Trans. Inf. Theory} {\bf 67}(5)
  (2021)  2581--2623, \url{https://doi.org/10.1109/TIT.2021.3062161}.

\bibitem{fang2020theory}
Z.~Fang, H.~Feng, S.~Huang and D.-X. Zhou, Theory of deep convolutional neural
  networks {II}: Spherical analysis, {\em Neural Netw.} {\bf 131}  (2020)
  154--162, \url{https://doi.org/10.1016/j.neunet.2020.07.029}.

\bibitem{FengHuangZhou2023}
H.~Feng, S.~Huang and D.-X. Zhou, Generalization analysis of {CNNs} for
  classification on spheres, {\em IEEE Trans. Neural Netw. Learn. Syst.} {\bf
  34}(9)  (2023)  6200--6213, \url{https://doi.org/10.1109/TNNLS.2021.3134675}.

\bibitem{feng2023radial}
H.~Feng, S.-B. Lin and D.-X. Zhou, Radial basis function approximation with
  distributively stored data on spheres, {\em Constr. Approx.} {\bf 60}(1)
  (2024)  1--31, \url{https://doi.org/10.1007/s00365-023-09649-x}.

\bibitem{griebel2006sparse}
M.~Griebel, Sparse grids for higher dimensional problems, in {\em Foundations
  of Computational Mathematics, {Santander} 2005\/},  eds. L.~M. Pardo,
  A.~Pinkus, E.~Suli and M.~J. Todd, {\em London Mathematical Society Lecture
  Note Series} {\bf 331} (Cambridge University Press, Cambridge, 2006), pp.
  106--161.
\newblock \url{https://doi.org/10.1017/CBO9780511721571.004}.

\bibitem{Guliyev2016}
N.~J. Guliyev and V.~E. Ismailov, A single hidden layer feedforward network
  with only one neuron in the hidden layer can approximate any univariate
  function, {\em Neural Comput.} {\bf 28}(7)  (2016)  1289--1304,
  \url{https://doi.org/10.1162/NECO_a_00849}.

\bibitem{Guliyev2018a}
N.~J. Guliyev and V.~E. Ismailov, Approximation capability of two hidden layer
  feedforward neural networks with fixed weights, {\em Neurocomputing} {\bf
  316}  (2018)  262--269, \url{https://doi.org/10.1016/j.neucom.2018.07.075}.

\bibitem{Guliyev2018b}
N.~J. Guliyev and V.~E. Ismailov, On the approximation by single hidden layer
  feedforward neural networks with fixed weights, {\em Neural Netw.} {\bf 98}
  (2018)  296--304, \url{https://doi.org/10.1016/j.neunet.2017.12.007}.

\bibitem{heLiXuZheng2020}
J.~He, L.~Li, J.~Xu and C.~Zheng, {ReLU} deep neural networks and linear finite
  elements, {\em J. Comput. Math.} {\bf 38}(3)  (2020)  502--527,
  \url{https://doi.org/10.4208/jcm.1901-m2018-0160}.

\bibitem{Nielsen1987}
R.~Hecht-Nielsen, {Kolmogorov}'s mapping neural network existence theorem, in
  {\em Proc. Int. Conf. on Neural Networks\/},  eds. M.~Caudill and C.~Butler
  {\bf III}, (IEEE, San Diego, 1987), pp. 11--14.

\bibitem{Helson1983}
H.~Helson, {\em Harmonic Analysis} (Addison-Wesley Publishing Company, 1983).

\bibitem{Hua1981}
L.~K. Hua and Y.~Wang, {\em Applications of Number Theory to Numerical
  Analysis} (Springer-Verlag, Berlin, Heidelberg, New York, 1981).

\bibitem{Ismailov2014}
V.~E. Ismailov, On the approximation by neural networks with bounded number of
  neurons in hidden layers, {\em J. Math. Anal. Appl.} {\bf 417}(2)  (2014)
  963--969, \url{https://doi.org/10.1016/j.jmaa.2014.03.092}.

\bibitem{Kolmogorov1957}
A.~N. Kolmogorov, On the representation of continuous functions of many
  variables by superposition of continuous functions of one variable and
  addition, {\em Dokl. Akad. Nauk SSSR} {\bf 114}(5)  (1957)  953--956.

\bibitem{KriegSonnleitner2025}
D.~Krieg and M.~Sonnleitner, Function recovery on manifolds using scattered
  data, {\em J. Approx. Theory} {\bf 305}  (2025) p. 106098,
  \url{https://doi.org/10.1016/j.jat.2024.106098}.

\bibitem{Kuipers1974}
L.~Kuipers and H.~Niederreiter, {\em Uniform Distribution of Sequences} (John
  Wiley \& Sons, New York, London, Sydney, 1974).

\bibitem{Kurkova1992}
V.~K{\r u}rkov{\'a}, {Kolmogorov}'s theorem and multilayer neural networks,
  {\em Neural Netw.} {\bf 5}(3)  (1992)  501--506,
  \url{https://doi.org/10.1016/0893-6080(92)90012-8}.

\bibitem{lei2025solving}
G.~Lei, Z.~Lei, L.~Shi, C.~Zeng and D.-X. Zhou, Solving {PDE}s on spheres with
  physics-informed convolutional neural networks, {\em Appl. Comput. Harmon.
  Anal.} {\bf 74}  (2025) 101714,
  \url{https://doi.org/10.1016/j.acha.2024.101714}.

\bibitem{LiShenYangZhang2026radius}
B.~Li, Z.~Shen, H.~Yang and S.~Zhang, Optimal tradeoffs between network size
  and parameter magnitude in neural approximation and minimax regression
  arXiv:2609.25710v1,  (2026), \url{https://arxiv.org/abs/2609.25710v1}.

\bibitem{li2026sobolev}
B.~Li, H.~Yang and S.~Zhang, Sobolev {A}pproximation by {F}ixed-{S}ize {N}eural
  {N}etworks with {A}rbitrary {A}ccuracy arXiv:2606.16975,  (2026),
  \url{https://arxiv.org/abs/2606.16975}.

\bibitem{LiFengZhou2024}
J.~Li, H.~Feng and D.-X. Zhou, Approximation analysis of {CNNs} from a feature
  extraction view, {\em Anal. Appl.} {\bf 22}(3)  (2024)  635--654,
  \url{https://doi.org/10.1142/S0219530524500015}.

\bibitem{liLinShen2023flows}
Q.~Li, T.~Lin and Z.~Shen, Deep learning via dynamical systems: An
  approximation perspective, {\em J. Eur. Math. Soc.} {\bf 25}(5)  (2023)
  1671--1709, \url{https://doi.org/10.4171/JEMS/1221}.

\bibitem{liLinShen2024invariants}
Q.~Li, T.~Lin and Z.~Shen, Deep neural network approximation of invariant
  functions through dynamical systems, {\em J. Mach. Learn. Res.} {\bf 25}(278)
   (2024)  1--57, \url{https://jmlr.org/papers/v25/22-0982.html}.

\bibitem{lin2021distributed}
S.-B. Lin, Y.~G. Wang and D.-X. Zhou, Distributed filtered hyperinterpolation
  for noisy data on the sphere, {\em SIAM J. Numer. Anal.} {\bf 59}(2)  (2021)
  634--659, \url{https://doi.org/10.1137/19M1281095}.

\bibitem{LinCaoXu2011}
S.~Lin, F.~Cao and Z.~Xu, Essential rate for approximation by spherical neural
  networks, {\em Neural Netw.} {\bf 24}(7)  (2011)  752--758,
  \url{https://doi.org/10.1016/j.neunet.2011.04.005}.

\bibitem{ling2018meshfree}
L.~Ling and Q.~Ye, On meshfree numerical differentiation, {\em Anal. Appl.}
  {\bf 16}(05)  (2018)  717--739,
  \url{https://doi.org/10.1142/S021953051850001X}.

\bibitem{liu2024kan}
Z.~Liu, Y.~Wang, S.~Vaidya, F.~Ruehle, J.~Halverson, M.~Solja{\v c}i{\'c},
  T.~Y. Hou and M.~Tegmark, {KAN}: {Kolmogorov--Arnold} networks, in {\em Proc.
  13th Int. Conf. Learning Representations (ICLR 2025)\/},  (Singapore, 2025),
  \url{https://openreview.net/forum?id=Ozo7qJ5vZi}.

\bibitem{lorentz1966}
G.~G. Lorentz, {\em Approximation of Functions} (Holt, Rinehart and Winston,
  1966).

\bibitem{Lu-Shen-Yang-Zhang2021c}
J.~Lu, Z.~Shen, H.~Yang and S.~Zhang, Deep {N}etwork {A}pproximation for
  {S}mooth {F}unctions, {\em SIAM J. Math. Anal.} {\bf 53}(5)  (2021)
  5465--5506, \url{https://doi.org/10.1137/20M134695X}.

\bibitem{pinkus1999}
V.~Maiorov and A.~Pinkus, Lower bounds for approximation by {MLP} neural
  networks, {\em Neurocomputing} {\bf 25}(1-3)  (1999)  81--91,
  \url{https://doi.org/10.1016/S0925-2312(98)00111-8}.

\bibitem{maoShiZhou2021radial}
T.~Mao, Z.~Shi and D.-X. Zhou, Theory of deep convolutional neural networks
  {III}: Approximating radial functions, {\em Neural Netw.} {\bf 144}  (2021)
  778--790, \url{https://doi.org/10.1016/j.neunet.2021.09.027}.

\bibitem{MhaskarBits2005}
H.~N. Mhaskar, On the representation of smooth functions on the sphere using
  finitely many bits, {\em Appl. Comput. Harmon. Anal.} {\bf 18}(3)  (2005)
  215--233, \url{https://doi.org/10.1016/j.acha.2004.11.004}.

\bibitem{MhaskarMao2024}
H.~N. Mhaskar and T.~Mao, Tractability of approximation by general shallow
  networks, {\em Anal. Appl.} {\bf 22}(3)  (2024)  535--568,
  \url{https://doi.org/10.1142/S0219530524400013}.

\bibitem{mhaskar1999approximation}
H.~N. Mhaskar, F.~J. Narcowich and J.~D. Ward, Approximation properties of
  zonal function networks using scattered data on the sphere, {\em Adv. Comput.
  Math.} {\bf 11}(2--3)  (1999)  121--137,
  \url{https://doi.org/10.1023/A:1018967708053}.

\bibitem{PageEtAl2003WMAP}
L.~Page, C.~Barnes, G.~Hinshaw, D.~N. Spergel, J.~L. Weiland, E.~Wollack, C.~L.
  Bennett, M.~Halpern, N.~Jarosik, A.~Kogut, M.~Limon, S.~S. Meyer, G.~S.
  Tucker and E.~L. Wright, First-year {Wilkinson Microwave Anisotropy Probe}
  ({WMAP}) observations: Beam profiles and window functions, {\em Astrophys. J.
  Suppl. Ser.} {\bf 148}(1)  (2003)  39--50.

\bibitem{PatelEtAl2010Mesh}
V.~Patel, Y.~Shi, P.~M. Thompson and A.~W. Toga, Mesh-based spherical
  deconvolution: A flexible approach to reconstruction of non-negative fiber
  orientation distributions, {\em NeuroImage} {\bf 51}(3)  (2010)  1071--1081.

\bibitem{Pinkus1999acta}
A.~Pinkus, Approximation theory of the {MLP} model in neural networks, {\em
  Acta Numer.} {\bf 8}  (1999)  143--195,
  \url{https://doi.org/10.1017/S0962492900002919}.

\bibitem{polya2004problems}
G.~P{\'o}lya and G.~Szeg{\H{o}}, {\em Problems and Theorems in Analysis},
  Classics in Mathematics (World Publishing Corporation, 2004).

\bibitem{pinns}
M.~Raissi, P.~Perdikaris and G.~E. Karniadakis, Physics-informed neural
  networks: A deep learning framework for solving forward and inverse problems
  involving nonlinear partial differential equations, {\em J. Comput. Phys.}
  {\bf 378}  (2019)  686--707, \url{https://doi.org/10.1016/j.jcp.2018.10.045}.

\bibitem{schmidt2021}
J.~Schmidt-Hieber, The {Kolmogorov}-{Arnold} representation theorem revisited,
  {\em Neural Netw.} {\bf 137}  (2021)  119--126,
  \url{https://doi.org/10.1016/j.neunet.2021.01.020}.

\bibitem{shahamCloningerCoifman2018}
U.~Shaham, A.~Cloninger and R.~R. Coifman, Provable approximation properties
  for deep neural networks, {\em Appl. Comput. Harmon. Anal.} {\bf 44}(3)
  (2018)  537--557, \url{https://doi.org/10.1016/j.acha.2016.04.003}.

\bibitem{shen2020}
Z.~Shen, H.~Yang and S.~Zhang, Deep network approximation characterized by
  number of neurons, {\em Commun. Comput. Phys.} {\bf 28}(5)  (2020)
  1768--1811.

\bibitem{Shen-Yang-Zhang2021b}
Z.~Shen, H.~Yang and S.~Zhang, Deep {N}etwork {W}ith {A}pproximation {E}rror
  {B}eing {R}eciprocal of {W}idth to {P}ower of {S}quare {R}oot of {D}epth,
  {\em Neural Comput.} {\bf 33}(4)  (2021)  1005--1036,
  \url{https://doi.org/10.1162/neco_a_01364}.

\bibitem{Shen-Yang-Zhang2021a}
Z.~Shen, H.~Yang and S.~Zhang, Neural network approximation: Three hidden
  layers are enough, {\em Neural Netw.} {\bf 141}  (2021)  160--173,
  \url{https://doi.org/10.1016/j.neunet.2021.04.011}.

\bibitem{SHEN2022101}
Z.~Shen, H.~Yang and S.~Zhang, Optimal approximation rate of relu networks in
  terms of width and depth, {\em J. Math. Pures Appl.} {\bf 157}  (2022)
  101--135.

\bibitem{siegel2023sobolev}
J.~W. Siegel, Optimal approximation rates for deep {ReLU} neural networks on
  {Sobolev} and {Besov} spaces, {\em J. Mach. Learn. Res.} {\bf 24}(357)
  (2023)  1--52, \url{https://jmlr.org/papers/v24/23-0025.html}.

\bibitem{siegelXu2022highorder}
J.~W. Siegel and J.~Xu, High-order approximation rates for shallow neural
  networks with cosine and {ReLU}$^k$ activation functions, {\em Appl. Comput.
  Harmon. Anal.} {\bf 58}  (2022)  1--26,
  \url{https://doi.org/10.1016/j.acha.2021.12.005}.

\bibitem{siegelXu2024sharp}
J.~W. Siegel and J.~Xu, Sharp bounds on the approximation rates, metric
  entropy, and $n$-widths of shallow neural networks, {\em Found. Comput.
  Math.} {\bf 24}(2)  (2024)  481--537,
  \url{https://doi.org/10.1007/s10208-022-09595-3}.

\bibitem{Sprecher1996}
D.~A. Sprecher, A numerical {I}mplementation of {Kolmogorov}'s
  {S}uperpositions, {\em Neural Netw.} {\bf 9}(5)  (1996)  765--772,
  \url{https://doi.org/10.1016/0893-6080(95)00081-X}.

\bibitem{Sprecher1997}
D.~A. Sprecher, A numerical {I}mplementation of {Kolmogorov}'s {S}uperpositions
  {II}, {\em Neural Netw.} {\bf 10}(3)  (1997)  447--457,
  \url{https://doi.org/10.1016/S0893-6080(96)00073-1}.

\bibitem{TahmasebiJegelka2023}
B.~Tahmasebi and S.~Jegelka, The exact sample complexity gain from invariances
  for kernel regression, in {\em Adv. Neural Inf. Process. Syst.\/},   {\bf
  36}, (New Orleans, Louisiana, 2023),
  \url{https://doi.org/10.52202/075280-2427}.

\bibitem{TournierEtAl2004Deconvolution}
J.-D. Tournier, F.~Calamante, D.~G. Gadian and A.~Connelly, Direct estimation
  of the fiber orientation density function from diffusion-weighted {MRI} data
  using spherical deconvolution, {\em NeuroImage} {\bf 23}(3)  (2004)
  1176--1185.

\bibitem{2000Approximation}
K.~Wang and L.~Li, {\em Harmonic Analysis and Approximation on the Unit Sphere}
  (Science Press, 2000).

\bibitem{wang-zhang2024}
Q.~Wang, S.~Zhang, D.~Zeng, Z.~Xie, H.~Guo, T.~Zeng and F.-L. Fan, Don't {F}ear
  {P}eculiar {A}ctivation {F}unctions: {EUAF} and {B}eyond, {\em Neural Netw.}
  {\bf 186}  (2025) p. 107258,
  \url{https://doi.org/10.1016/j.neunet.2025.107258}.

\bibitem{Yarotsky2022}
D.~Yarotsky, Error bounds for approximations with deep {ReLU} networks, {\em
  Neural Netw.} {\bf 94}  (2017)  103--114,
  \url{https://doi.org/10.1016/j.neunet.2017.07.002}.

\bibitem{Yarosky2021}
D.~Yarotsky, Elementary {S}uperexpressive {A}ctivations, in {\em Proc. 38th
  Int. Conf. Machine Learning (ICML 2021)\/},  {\em Proceedings of Machine
  Learning Research} {\bf 139}, (PMLR, Jul 2021), pp. 11932--11940,
  \url{https://proceedings.mlr.press/v139/yarotsky21a.html}.

\bibitem{zhang2026fourier}
S.~Zhang, H.~Zhao, Y.~Zhong and H.~Zhou, {Fourier} {M}ulti-{C}omponent and
  {M}ulti-{L}ayer {N}eural {N}etworks: {U}nlocking {H}igh-{F}requency
  {P}otential, {\em Neural Netw.} {\bf 204}  (2026) p. 109268,
  \url{https://doi.org/10.1016/j.neunet.2026.109268}.

\bibitem{Zhang2020a}
S.~Zhang, Deep neural network approximation via function compositions, PhD
  thesis, National University of Singapore (Singapore, 2020).

\bibitem{ZhangLuZhao2024Diverse}
S.~Zhang, J.~Lu and H.~Zhao, Deep network approximation: Beyond {ReLU} to
  diverse activation functions, {\em J. Mach. Learn. Res.} {\bf 25}(35)  (2024)
   1--39, \url{https://www.jmlr.org/papers/v25/23-0912.html}.

\bibitem{zhang2022}
S.~Zhang, Z.~Shen and H.~Yang, Deep {N}etwork {A}pproximation: {A}chieving
  {A}rbitrary {A}ccuracy with {F}ixed {N}umber of {N}eurons, {\em J. Mach.
  Learn. Res.} {\bf 23}(276)  (2022)  1--60,
  \url{https://www.jmlr.org/papers/volume23/21-1404/21-1404.pdf}.

\bibitem{zhou2018distributed}
D.-X. Zhou, Deep distributed convolutional neural networks: Universality, {\em
  Anal. Appl.} {\bf 16}(6)  (2018)  895--919,
  \url{https://doi.org/10.1142/S0219530518500124}.

\bibitem{zhou2020downsampling}
D.-X. Zhou, Theory of deep convolutional neural networks: Downsampling, {\em
  Neural Netw.} {\bf 124}  (2020)  319--327,
  \url{https://doi.org/10.1016/j.neunet.2020.01.018}.

\bibitem{Zhou2020}
D.-X. Zhou, Universality of deep convolutional neural networks, {\em Appl.
  Comput. Harmon. Anal.} {\bf 48}(2)  (2020)  787--794,
  \url{https://doi.org/10.1016/j.acha.2019.06.004}.

\end{thebibliography}
\end{document}